\documentclass[11pt,reqno]{amsart}
\usepackage[a4paper,left=1.05in,right=1.05in,top=1.1in,bottom=1.1in]{geometry}
\usepackage{amsmath,amssymb,amsthm}
\usepackage{xcolor,enumitem,microtype}
\usepackage[colorlinks=true,linkcolor=blue!45!black,citecolor=blue!40!black,urlcolor=blue!45!black]{hyperref}
\allowdisplaybreaks[2]
\newcommand{\R}{\mathbb{R}}
\newcommand{\N}{\mathbb{N}}
\newcommand{\E}{\mathbb{E}}
\newcommand{\Cov}{\operatorname{Cov}}
\newcommand{\norm}[1]{\left\lVert #1 \right\rVert}
\newcommand{\abs}[1]{\left\lvert #1 \right\rvert}

\newtheorem{theorem}{Theorem}[section]
\newtheorem{lemma}[theorem]{Lemma}
\newtheorem{proposition}[theorem]{Proposition}
\newtheorem{corollary}[theorem]{Corollary}
\theoremstyle{definition}
\newtheorem{definition}[theorem]{Definition}
\theoremstyle{remark}
\newtheorem{remark}[theorem]{Remark}

\title[Quantitative independence of multiple integrals]{A quantitative independence criterion\\for multiple stochastic integrals}
\author{Solesne Bourguin}
\address{Universit\'e Gustave Eiffel, Universit\'e Paris Est Cr\'eteil, CNRS, LAMA UMR8050, F-77447 Marne-la-Vall\'ee, France}
\email{solesne.bourguin@math.cnrs.fr}
\author{Ciprian A.~Tudor}
\address{Universit\'e de Lille, CNRS, Laboratoire Paul Painlev\'e UMR 8524, F-59655 Villeneuve d'Ascq, France}
\email{ciprian.tudor@univ-lille.fr}
\author{J\'er\'emy Zurcher}
\address{Georgia Institute of Technology, School of Mathematics, Atlanta, GA, 30332, USA}
\email{jzurcher3@gatech.edu}
\hypersetup{
 pdftitle={A quantitative independence criterion for multiple stochastic integrals},
 pdfauthor={Solesne Bourguin, Ciprian A. Tudor, J\'er\'emy Zurcher},
 pdfsubject={Quantitative \"{U}st\"{u}nel--Zakai criterion for multiple Wiener--It\^{o} integrals},
 pdfkeywords={multiple Wiener-Ito integrals, independence, Gaussian interpolation, Wasserstein distance, Zolotarev distance}
}

\begin{document}
\begin{abstract}
We establish the first quantitative version of the
\"{U}st\"{u}nel--Zakai independence criterion for vectors of multiple
Wiener--It\^{o} integrals.
Let $\mathbb F=\left(I_{p_1}\left(f_1\right),\ldots,I_{p_d}\left(f_d\right)\right)$ and
$\mathbb G=\left(I_{q_1}\left(g_1\right),\ldots,I_{q_e}\left(g_e\right)\right)$ be two vectors of
multiple integrals of arbitrary orders with respect to a common isonormal
Gaussian process over a separable Hilbert space $H$.
For a single pair $F=I_p\left(f\right)$, $G=I_q\left(g\right)$, the
\emph{independence defect}
$\Delta_{p,q}\left(f,g\right)=\Cov\left(F^2,G^2\right)$ vanishes if and
only if $F$ and $G$ are independent, by the results of
\"{U}st\"{u}nel--Zakai and Rosi\'{n}ski--Samorodnitsky.
We prove that the smooth Wasserstein distance $d_2$ between the joint
law $\mathcal L\left(\mathbb F,\mathbb G\right)$ and the product law
$\mathcal L\left(\mathbb F\right)\otimes\mathcal L\left(\mathbb G\right)$ satisfies
$d_2\left(\mathcal L\left(\mathbb F,\mathbb G\right),\mathcal L\left(\mathbb F\right)\otimes\mathcal L\left(\mathbb G\right)\right)\leq C_{\mathbf p,\mathbf q}\sqrt{\boldsymbol\Delta\left(\mathbf f,\mathbf g\right)}$,
where $\boldsymbol\Delta\left(\mathbf f,\mathbf g\right)=\sum_{i=1}^{d}\sum_{j=1}^{e}\Delta_{p_i,q_j}\left(f_i,g_j\right)$
is the total independence defect and $C_{\mathbf p,\mathbf q}$ depends
only on the chaos orders $\left(p_1,\ldots,p_d,q_1,\ldots,q_e\right)$.
The Wasserstein distances satisfy the analogous bounds
$W_r\left(\mathcal L\left(\mathbb F,\mathbb G\right),\mathcal L\left(\mathbb F\right)\otimes\mathcal L\left(\mathbb G\right)\right)\leq C_{\mathbf p,\mathbf q}'\boldsymbol\Delta\left(\mathbf f,\mathbf g\right)^{1/4}$
for $r\in\left\{1,2\right\}$.
Both exponents are shown to be optimal.
The bounds are explicit and non-asymptotic, require no assumption on the
marginal laws, and in particular quantify the asymptotic independence
criterion of Nourdin and Rosi\'{n}ski.
The proof relies on a Gaussian interpolation between the original pair
$\left(\mathbb F,\mathbb G\right)$ and an independent copy with the same
marginals, combined with Malliavin integration by parts and a
product-formula estimate for cross-contractions.
\end{abstract}
\maketitle

\section{Introduction}

The characterization of independence between multiple
Wiener--It\^{o} integrals is a classical and fundamental
problem in Gaussian analysis.
Let $W=\left(W\left(h\right),h\in H\right)$ be an isonormal Gaussian process
over a real separable Hilbert space $H$, and let
$I_p\left(f\right)$ and $I_q\left(g\right)$ denote multiple Wiener--It\^{o}
integrals of orders $p$ and $q$ respectively.
The first complete answer to this problem was given by
\"{U}st\"{u}nel and Zakai~\cite{UZ89,UZ90} (see also~\cite{Ka91}), who proved that $I_p\left(f\right)$ and $I_q\left(g\right)$ are
independent if and only if their order-one contraction
vanishes: $f\otimes_1 g=0$ in $H^{\otimes\left(p+q-2\right)}$.
This result is remarkable because it reduces a
probabilistic question -- independence of two random
variables -- to a purely analytic condition on the
deterministic kernels that define them.
The criterion is both simple to state and easy to check,
since it involves only a single contraction rather than
the full joint distribution.

An equivalent reformulation was obtained in~\cite{RS94}:
$I_p\left(f\right)$ and $I_q\left(g\right)$ are independent if and only if
$\Cov\left(I_p\left(f\right)^2,I_q\left(g\right)^2\right)=0$.
Complementary results on independence and conditioning on
Wiener space were obtained in~\cite{NUZ90,NUZ92}.
The importance of these criteria lies in their
versatility: the condition $f\otimes_1 g=0$ is algebraic
and can be verified directly from the kernels, making it
a practical tool whenever several functionals of the same
Gaussian field have to be analyzed jointly, as in multivariate
limit theorems.

Starting from these qualitative independence criteria,
a substantial body of work has developed around the
notion of \emph{asymptotic independence} for sequences
of multiple integrals.
In~\cite{NR} the authors characterized asymptotic
independence of blocks of multiple integrals via the
behavior of all contraction norms and of the covariances
of the squares
\begin{equation*}
\Delta_{p,q}\left(f,g\right)
=\Cov\left(I_p\left(f\right)^2,I_q\left(g\right)^2\right),
\end{equation*}
a quantity which we call the \emph{independence defect}
(see Definition~\ref{def:defect}).
As a consequence of this characterization, they derived the fourth
moment theorem of Nualart and Peccati~\cite{NuPe05} and several of its
extensions.
This line of research was pursued in~\cite{NNP} by
analyzing the concept of strong asymptotic independence
of multiple integrals via Malliavin calculus techniques.

The natural next step is to quantify independence:
given that $\Delta_{p,q}\left(f,g\right)$ is small but not zero,
how close are the joint and product laws?
This question has been addressed in a series of recent
works under the additional assumption that one of the two
blocks converges to a Gaussian (or Gamma) limit.
Specifically,~\cite{Tu25}, inspired by~\cite{Pi}, develops a
multidimensional Stein--Malliavin calculus which bounds the
Wasserstein distance between the joint law of a pair
$\left(X,\mathbb Y\right)$, where $X$ is a random variable and
$\mathbb Y$ a random vector, and the product of a centered
\emph{Gaussian} law with the law of $\mathbb Y$, leading to
quantitative asymptotic independence results.
This was extended to the multivariate Gaussian setting by~\cite{TZ25} and to the Gamma approximation setting by~\cite{TZALEA}.
The qualitative counterpart of these bounds -- when does
independence hold exactly? -- was recently studied in~\cite{NT25}.

The purpose of the present paper is to provide the first
\emph{quantitative} version of the
\"{U}st\"{u}nel--Zakai criterion, both in the univariate
and multivariate settings.
We go in the same direction as the works quoted above, but
\emph{without} any Gaussian limit assumption: both
blocks $\mathbb F$ and $\mathbb G$ are fixed vectors
of multiple integrals of arbitrary orders, no assumption is made on
their marginal laws, and we bound the distance to
independence directly in terms of the total defect
$\boldsymbol\Delta\left(\mathbf f,\mathbf g\right)$.
The bounds are explicit, their exponents are optimal, and they hold
both for the smooth Wasserstein distance and for the Wasserstein
distances $W_1$ and $W_2$.

Our results may be seen as an independence counterpart of the
quantitative fourth moment theorem. If $F$ is a multiple integral of
order $q\geq2$ with $\E\left(F^2\right)=1$, the fourth moment theorem of
Nualart and Peccati~\cite{NuPe05}, made quantitative by Nourdin and
Peccati~\cite{NoPe09}, shows that the single number
$\E\left(F^4\right)-3$ controls the distance between the law of $F$ and
the standard Gaussian law. In the same way, we show that the single
number $\Cov\left(F^2,G^2\right)$ controls the distance between the
joint law of a pair $\left(F,G\right)$ of multiple integrals and the
product of its marginals, and that this remains true for vectors.

\subsection{Main results}\label{sec:main-results}

We refer to Subsection~\ref{sec:notation} for unexplained notation.
Let $W$ be as above, fix $d,e\geq1$ and
$p_1,\ldots,p_d,q_1,\ldots,q_e\geq1$, and consider vectors of multiple
integrals
\begin{equation}
\label{eq:FG-vectors}
\mathbb F
=\left(I_{p_1}\left(f_1\right),\ldots,I_{p_d}\left(f_d\right)\right)
\quad\text{and}\quad
\mathbb G
=\left(I_{q_1}\left(g_1\right),\ldots,I_{q_e}\left(g_e\right)\right),
\end{equation}
where $f_i\in H^{\odot p_i}$ and $g_j\in H^{\odot q_j}$. We write
$\mathbf f=\left(f_1,\ldots,f_d\right)$, $\mathbf g=\left(g_1,\ldots,g_e\right)$,
$\mathbf p=\left(p_1,\ldots,p_d\right)$ and
$\mathbf q=\left(q_1,\ldots,q_e\right)$, and we denote by
\begin{equation*}
\boldsymbol\Delta\left(\mathbf f,\mathbf g\right)
=\sum_{i=1}^d\sum_{j=1}^e\Delta_{p_i,q_j}\left(f_i,g_j\right)
\end{equation*}
the total independence defect. We compare the joint law
$\mathcal L\left(\mathbb F,\mathbb G\right)$ with the product law
$\mathcal L\left(\mathbb F\right)\otimes\mathcal L\left(\mathbb G\right)$
by means of the smooth Wasserstein distance $d_2$, based on $C_b^2$
test functions, and of the Wasserstein distances $W_1$ and $W_2$, whose
precise definitions are recalled in Subsection~\ref{sec:distances}.

Our bounds are expressed through the following explicit quantities. For
$p,q\geq1$ and $1\leq\ell\leq p\wedge q$, set
\begin{equation}
\label{eq:kappa}
\kappa_{p,q,\ell}
=pq\left(\ell-1\right)!\binom{p-1}{\ell-1}\binom{q-1}{\ell-1}
\sqrt{\left(p+q-2\ell\right)!},
\qquad
c_{p,q}^+=\max_{1\leq\ell\leq p\wedge q}\kappa_{p,q,\ell},
\end{equation}
and, for $f\in H^{\odot p}$ and $g\in H^{\odot q}$,
\begin{equation}
\label{eq:A-kappa}
\mathcal A_{p,q}\left(f,g\right)
=\left(\sum_{\ell=1}^{p\wedge q}\kappa_{p,q,\ell}^2
\norm{f\otimes_\ell g}^2\right)^{1/2},
\qquad
\mathfrak d_{p,q}\left(f,g\right)
=\left(\sum_{\ell=1}^{p\wedge q}\norm{f\otimes_\ell g}^2\right)^{1/2}.
\end{equation}
Thus $\mathcal A_{p,q}\left(f,g\right)$ is a weighted Euclidean norm of all
the cross-contractions $f\otimes_\ell g$, and
$\mathcal A_{p,q}\left(f,g\right)\leq c_{p,q}^+\mathfrak d_{p,q}\left(f,g\right)$.
For the blocks, we collect these quantities in the $d\times e$ matrix
\begin{equation}
\label{eq:A-matrix}
\mathbf A\left(\mathbf f,\mathbf g\right)
=\left(\mathcal A_{p_i,q_j}\left(f_i,g_j\right)\right)_{1\leq i\leq d,\
1\leq j\leq e},
\end{equation}
whose entrywise $\ell^1$ norm and Hilbert--Schmidt norm are denoted by
$\norm{\mathbf A\left(\mathbf f,\mathbf g\right)}_{\ell^1}$ and
$\norm{\mathbf A\left(\mathbf f,\mathbf g\right)}_{\mathrm{HS}}$, and we set
\begin{equation}
\label{eq:Ddef}
\mathfrak D\left(\mathbf f,\mathbf g\right)
=\sum_{i=1}^d\sum_{j=1}^e\mathfrak d_{p_i,q_j}\left(f_i,g_j\right),
\qquad
c_{\mathbf p,\mathbf q}^+=\max_{i,j}c_{p_i,q_j}^+.
\end{equation}

We first state our main result in the simplest case of a single pair.

\begin{theorem}
\label{cor:single-pair}
Let $p,q\geq1$, $f\in H^{\odot p}$ and $g\in H^{\odot q}$, and set
$F=I_p\left(f\right)$ and $G=I_q\left(g\right)$. Then
\begin{equation}
\label{eq:single-pair}
d_2\left(\mathcal L\left(F,G\right),
\mathcal L\left(F\right)\otimes\mathcal L\left(G\right)\right)
\leq\mathcal A_{p,q}\left(f,g\right)
\leq\frac{c_{p,q}^+}{\sqrt{p!q!}}
\sqrt{\Cov\left(F^2,G^2\right)}.
\end{equation}
\end{theorem}

By Theorem~\ref{tt1}, the right-hand side of \eqref{eq:single-pair}
vanishes if and only if $F$ and $G$ are independent, so that
Theorem~\ref{cor:single-pair} is a quantitative form of the
\"{U}st\"{u}nel--Zakai criterion. The constants are explicit: for
instance $c_{1,1}^+=1$ and $c_{2,2}^+=4\sqrt2$, so that, for two double
integrals $F=I_2\left(f\right)$ and $G=I_2\left(g\right)$,
\begin{equation*}
d_2\left(\mathcal L\left(F,G\right),
\mathcal L\left(F\right)\otimes\mathcal L\left(G\right)\right)
\leq2\sqrt2\sqrt{\Cov\left(F^2,G^2\right)}.
\end{equation*}
The multivariate version reads as follows.

\begin{theorem}
\label{thm:main-new}
Let $\mathbb F$ and $\mathbb G$ be as in \eqref{eq:FG-vectors}. Then
\begin{align}
d_2\left(\mathcal L\left(\mathbb F,\mathbb G\right),
\mathcal L\left(\mathbb F\right)\otimes\mathcal L\left(\mathbb G\right)\right)
&\leq\norm{\mathbf A\left(\mathbf f,\mathbf g\right)}_{\ell^1}
\label{eq:main-A}\\
&\leq c_{\mathbf p,\mathbf q}^+\mathfrak D\left(\mathbf f,\mathbf g\right)
\label{eq:main-D}\\
&\leq C_{\mathbf p,\mathbf q}
\sqrt{\boldsymbol\Delta\left(\mathbf f,\mathbf g\right)},
\label{eq:main-Delta}
\end{align}
where
\begin{equation}
\label{eq:C-pq}
C_{\mathbf p,\mathbf q}
=c_{\mathbf p,\mathbf q}^+
\left(\sum_{i=1}^d\sum_{j=1}^e\frac{1}{p_i!q_j!}\right)^{1/2}.
\end{equation}
In particular, the distance in \eqref{eq:main-A} vanishes if and only if
$f_i\otimes_1g_j=0$ for every $i,j$.
\end{theorem}

The bound is explicit, non-asymptotic, and expressed
directly in terms of all cross-contraction norms
$\norm{f_i\otimes_r g_j}$.
In particular, it is sharp at zero: by the
\"{U}st\"{u}nel--Zakai criterion, $d_2=0$ if and only if
$f_i\otimes_1 g_j=0$ for all $i,j$, which is exactly when
the right-hand side vanishes.
No ordering between the chaos orders $p_i$ and $q_j$ is required, and
the constants depend only on these orders. In particular,
Theorem~\ref{thm:main-new} applies to sequences: if $\mathbb F_n$ and
$\mathbb G_n$ are as in \eqref{eq:FG-vectors}, with kernels
$\mathbf f_n$ and $\mathbf g_n$ and fixed chaos orders, then
\begin{equation*}
d_2\left(\mathcal L\left(\mathbb F_n,\mathbb G_n\right),
\mathcal L\left(\mathbb F_n\right)\otimes\mathcal L\left(\mathbb G_n\right)\right)
\leq C_{\mathbf p,\mathbf q}
\sqrt{\boldsymbol\Delta\left(\mathbf f_n,\mathbf g_n\right)},
\end{equation*}
which quantifies the fact, established in~\cite{NR}, that the
convergence $\boldsymbol\Delta\left(\mathbf f_n,\mathbf g_n\right)\to0$
implies the asymptotic independence of $\mathbb F_n$ and $\mathbb G_n$.

We further prove an analogue for the Wasserstein distances.

\begin{theorem}
\label{thm:W2}
Let $\mathbb F$ and $\mathbb G$ be as in \eqref{eq:FG-vectors}, and set
$\mu=\mathcal L\left(\mathbb F,\mathbb G\right)$ and
$\nu=\mathcal L\left(\mathbb F\right)\otimes\mathcal L\left(\mathbb G\right)$.
Then
\begin{equation}
\label{eq:W2-A}
W_2\left(\mu,\nu\right)
\leq
2\min\left\{
\norm{\mathbf A\left(\mathbf f,\mathbf g\right)}_{\ell^1}^{1/2},
\left(d\wedge e\right)^{1/4}
\norm{\mathbf A\left(\mathbf f,\mathbf g\right)}_{\mathrm{HS}}^{1/2}
\right\}.
\end{equation}
Consequently,
\begin{equation}
\label{eq:W2-D-direct}
W_2\left(\mu,\nu\right)
\leq 2\left(c_{\mathbf p,\mathbf q}^+\right)^{1/2}
\mathfrak D\left(\mathbf f,\mathbf g\right)^{1/2}
\end{equation}
and
\begin{equation}
\label{eq:W2-Delta-direct}
W_2\left(\mu,\nu\right)
\leq
C_{\mathbf p,\mathbf q}'
\boldsymbol\Delta\left(\mathbf f,\mathbf g\right)^{1/4},
\end{equation}
where
\begin{equation}
\label{eq:K-orders-W2}
C_{\mathbf p,\mathbf q}'
=2\left(d\wedge e\right)^{1/4}\left(\max_{1\leq i\leq d,\ 1\leq j\leq e}
\frac{c_{p_i,q_j}^+}{\sqrt{p_i!q_j!}}\right)^{1/2}.
\end{equation}
The same estimates hold with $W_2$ replaced by $W_1$.
\end{theorem}

The exponent $1/4$ in \eqref{eq:W2-Delta-direct}, instead of $1/2$ in
\eqref{eq:main-Delta}, comes from the comparison between $W_2$ and the
second Zolotarev distance (see Subsection~\ref{sec:method}). The next
result shows that this loss is unavoidable in the multivariate setting.

\begin{theorem}
\label{thm:optimality}
The exponents in Theorems~\ref{thm:main-new} and~\ref{thm:W2} are
optimal. More precisely, the following holds.
\begin{enumerate}[label=\textup{(\roman*)},leftmargin=*]
\item For every $\gamma>1$ (respectively $\gamma>1/2$), there is no
finite constant $C_\gamma$ such that
\begin{equation*}
d_2\left(\mathcal L\left(F,G\right),
\mathcal L\left(F\right)\otimes\mathcal L\left(G\right)\right)
\leq C_\gamma\mathcal A_{1,1}\left(f,g\right)^\gamma
\quad\left(\text{respectively }
\leq C_\gamma\Delta_{1,1}\left(f,g\right)^\gamma\right)
\end{equation*}
for all standard Gaussian random variables $F=I_1\left(f\right)$ and
$G=I_1\left(g\right)$.
\item Let $r\in\left\{1,2\right\}$. For every $\gamma>1/2$ and every
$\eta>1/4$, there is no finite constant $C$ such that one of the bounds
\begin{equation*}
W_r\left(\mu,\nu\right)
\leq C\norm{\mathbf A\left(\mathbf f,\mathbf g\right)}_{\ell^1}^\gamma,
\qquad
W_r\left(\mu,\nu\right)
\leq C\norm{\mathbf A\left(\mathbf f,\mathbf g\right)}_{\mathrm{HS}}^\gamma,
\qquad
W_r\left(\mu,\nu\right)
\leq C\boldsymbol\Delta\left(\mathbf f,\mathbf g\right)^\eta
\end{equation*}
holds for all vectors $\mathbb F$ and $\mathbb G$ as in
\eqref{eq:FG-vectors} with $d=e=2$, $p_1=p_2=q_1=q_2=1$ and standard
Gaussian components, where
$\mu=\mathcal L\left(\mathbb F,\mathbb G\right)$ and
$\nu=\mathcal L\left(\mathbb F\right)\otimes\mathcal L\left(\mathbb G\right)$.
\end{enumerate}
\end{theorem}

Both exponents are thus optimal: the square-root power
in $\boldsymbol\Delta$ for $d_2$ and the fourth-root
power for $W_2$ cannot be improved in general.
The example behind part~\textup{(ii)} is genuinely multivariate: for a
single pair in the first Wiener chaos, $W_2$ is of order
$\sqrt{\Delta_{1,1}}$ (see Section~\ref{sec:concluding}), and we do not
know whether the exponent $1/4$ can be improved when $d=e=1$ and the
chaos orders are larger. Note also that, for standard Gaussian random
variables $F=I_1\left(f\right)$ and $G=I_1\left(g\right)$, one has
$\mathcal A_{1,1}\left(f,g\right)=\abs{\left\langle f,g\right\rangle_H}$
and the proof of part~\textup{(i)} gives
$d_2\left(\mathcal L\left(F,G\right),\mathcal L\left(F\right)\otimes\mathcal L\left(G\right)\right)\geq
e^{-1}\abs{\left\langle f,g\right\rangle_H}$: in this case the
constant in \eqref{eq:main-A} is optimal up to the factor $e$.

Finally, the interpolation argument yields a covariance inequality
which only involves first derivatives of the test functions.

\begin{corollary}
\label{cor:covariance}
Let $\mathbb F$ and $\mathbb G$ be as in \eqref{eq:FG-vectors}. For all
Lipschitz functions $\varphi\colon\R^d\to\R$ and $\psi\colon\R^e\to\R$,
\begin{equation}
\label{eq:covariance-inequality}
\begin{split}
\abs{\Cov\left(\varphi\left(\mathbb F\right),\psi\left(\mathbb G\right)\right)}
&\leq\operatorname{Lip}\left(\varphi\right)\operatorname{Lip}\left(\psi\right)
\norm{\mathbf A\left(\mathbf f,\mathbf g\right)}_{\mathrm{HS}}\\
&\leq\operatorname{Lip}\left(\varphi\right)\operatorname{Lip}\left(\psi\right)
\max_{i,j}\frac{c_{p_i,q_j}^+}{\sqrt{p_i!q_j!}}
\sqrt{\boldsymbol\Delta\left(\mathbf f,\mathbf g\right)}.
\end{split}
\end{equation}
\end{corollary}

The first inequality in \eqref{eq:covariance-inequality} is sharp: for
$d=e=1$, $p_1=q_1=1$ and $\varphi=\psi=\operatorname{Id}$, both sides
are equal to $\abs{\left\langle f_1,g_1\right\rangle_H}$.
Corollary~\ref{cor:covariance} may be seen as a two-block version of
the covariance identities of Houdr\'e and P\'erez-Abreu~\cite{HPA95},
in which the bound vanishes exactly when the two blocks are
independent.

\subsection{Method}\label{sec:method}
The proof rests on a Gaussian interpolation argument,
different in spirit from the Stein--Malliavin approaches
used in the related works quoted above.
Stein's method requires a characterizing operator for the target law,
which is available for Gaussian or Gamma targets but not for the product
law $\mathcal L\left(\mathbb F\right)\otimes\mathcal L\left(\mathbb G\right)$
of two arbitrary vectors of multiple integrals. We therefore connect the
joint law and the product law directly.
We introduce two isonormal Gaussian processes $W'$ and $W''$ over
$H$ such that $W$, $W'$ and $W''$ are independent, and define, for
$s\in\left[0,1\right]$,
\begin{equation*}
W_s^{\left(1\right)}\left(u\right)=\sqrt{s}W\left(u\right)+\sqrt{1-s}W'\left(u\right),
\qquad
W_s^{\left(2\right)}\left(u\right)=\sqrt{s}W\left(u\right)+\sqrt{1-s}W''\left(u\right),
\qquad u\in H.
\end{equation*}
Setting $F_{i,s}=I_{p_i}^{W_s^{\left(1\right)}}\left(f_i\right)$ and
$G_{j,s}=I_{q_j}^{W_s^{\left(2\right)}}\left(g_j\right)$, we form the interpolating
vectors
$\mathbb F_s=\left(F_{1,s},\ldots,F_{d,s}\right)$ and
$\mathbb G_s=\left(G_{1,s},\ldots,G_{e,s}\right)$.
One has
\begin{equation*}
\left(\mathbb F_1,\mathbb G_1\right)
=\left(\mathbb F,\mathbb G\right),
\qquad
\mathcal L\left(\mathbb F_0,\mathbb G_0\right)
=\mathcal L\left(\mathbb F\right)\otimes\mathcal L\left(\mathbb G\right),
\end{equation*}
since at $s=0$ the two paths are driven by the independent
processes $W'$ and $W''$.
For any $h\in C_b^2$, the fundamental theorem of calculus
gives
\begin{equation*}
\E\left(h\left(\mathbb F,\mathbb G\right)\right)
-\E\left(h\left(\mathbb F_0,\mathbb G_0\right)\right)
=\int_0^1
\frac{d}{ds}
\E\left(h\left(\mathbb F_s,\mathbb G_s\right)\right)ds.
\end{equation*}
A Gaussian integration-by-parts formula, in the spirit of the covariance
identities of~\cite{HPA95}, shows that the
integrand equals
\begin{equation*}
\sum_{i,j}\E\left(
\partial_{x_i y_j}^2 h\left(\mathbb F_s,\mathbb G_s\right)
\left\langle D^{\left(1\right)}F_{i,s},D^{\left(2\right)}G_{j,s}\right\rangle_H
\right),
\end{equation*}
where $D^{\left(1\right)}$ and $D^{\left(2\right)}$ are the intrinsic Malliavin
gradients associated with the isonormal processes
$W_s^{\left(1\right)}$ and $W_s^{\left(2\right)}$ respectively.
Since $h\in C_b^2$, the mixed partials $\partial_{x_iy_j}^2 h$
are bounded, and a product-formula computation bounds
$\norm{\left\langle D^{\left(1\right)}F_{i,s},D^{\left(2\right)}G_{j,s}\right\rangle_H}_{L^2\left(\Omega\right)}$
in terms of the cross-contractions $\norm{f_i\otimes_r g_j}$,
yielding the $d_2$ bound. The $W_2$ bound then follows
from a comparison with the second Zolotarev distance,
defined for probability measures $\mu,\nu$ on $\R^n$ with the same mean by
\begin{equation*}
Z_2\left(\mu,\nu\right)
=\sup\left\{
\abs{\int u d\mu-\int u d\nu}:
u\in C^{1,1}\left(\R^n\right),\
\operatorname{Lip}\left(\nabla u\right)\leq1
\right\},
\end{equation*}
to which the same Gaussian interpolation identity applies,
combined with the inequality
$\frac{1}{4}W_2\left(\mu,\nu\right)^2\leq Z_2\left(\mu,\nu\right)$
of Bo{\l}botowski and Bouchitt\'{e}~\cite{BB26}.

\subsection{Organization of the paper}
Section~\ref{sec:prelim} fixes the notation and collects the necessary
background on Wiener chaos, Malliavin calculus, the qualitative
independence criteria of \"{U}st\"{u}nel--Zakai, and the distances
between probability measures used in the paper.
Section~\ref{sec:Gaussian_interpolation} contains the two main tools:
the Gaussian interpolation identity
(Lemma~\ref{lem:interpolation-identity}) and the key cross-gradient
estimate (Lemma~\ref{lem:cross-malliavin}).
Section~\ref{sec:proofs} proves Theorems~\ref{cor:single-pair},~\ref{thm:main-new} and~\ref{thm:W2} and Corollary~\ref{cor:covariance},
the Wasserstein bounds being derived via the Zolotarev distance in
Subsection~\ref{sec:W2}.
Section~\ref{sec:optimality} establishes the optimality of the
exponents (Theorem~\ref{thm:optimality}), and
Section~\ref{sec:concluding} contains some concluding remarks and open
questions.

\section{Preliminaries}\label{sec:prelim}

This section collects the background material needed throughout the
paper. Subsection~\ref{sec:notation} fixes the notation,
Subsection~\ref{app} recalls the elements of Wiener chaos and Malliavin
calculus, Subsection~\ref{sec:indep} presents the independence criteria
for multiple Wiener--It\^{o} integrals that motivate our work, and
Subsection~\ref{sec:distances} defines the distances between probability
measures used in the paper.

\subsection{Notation}\label{sec:notation}

Throughout the paper, $H$ is a real separable Hilbert space. For
$n\geq1$, $H^{\otimes n}$ denotes the $n$th tensor power of $H$ and
$H^{\odot n}$ its closed subspace of symmetric tensors, and
$\widetilde f$ denotes the symmetrization of $f\in H^{\otimes n}$.
Recall that $\norm{\widetilde f}\leq\norm{f}$. When no confusion is
possible, we write $\norm{\cdot}$ and $\left\langle\cdot,\cdot\right\rangle$
for the norm and the inner product of $H^{\otimes n}$. For $a,b\in\R$, we
write $a\wedge b=\min\left\{a,b\right\}$.

Let $\left(e_k\right)_{k\geq1}$ be an orthonormal basis of $H$. For
$f\in H^{\odot n}$, $g\in H^{\odot m}$ and $1\leq r\leq n\wedge m$, the
contraction of order $r$ of $f$ and $g$ is the element of
$H^{\otimes\left(n+m-2r\right)}$ defined by
\begin{equation*}
f\otimes_r g
=\sum_{k_1,\ldots,k_r\geq1}
\left\langle f,e_{k_1}\otimes\cdots\otimes e_{k_r}\right\rangle_{H^{\otimes r}}
\otimes
\left\langle g,e_{k_1}\otimes\cdots\otimes e_{k_r}\right\rangle_{H^{\otimes r}},
\end{equation*}
where $\left\langle f,e_{k_1}\otimes\cdots\otimes e_{k_r}\right\rangle_{H^{\otimes r}}\in H^{\otimes\left(n-r\right)}$
denotes the partial inner product in the first $r$ variables. This
definition does not depend on the choice of the basis, and we set
$f\otimes_0 g=f\otimes g$. One has
$\norm{f\otimes_r g}\leq\norm{f}\norm{g}$. In general, $f\otimes_r g$
is not symmetric, and we denote by $f\widetilde\otimes_r g$ its
symmetrization (see, e.g.,~\cite[Section~1.1.2]{N}). When
$H=L^2\left(E,\mathcal E,\lambda\right)$ with $\lambda$ a
$\sigma$-finite non-atomic measure, one has
$H^{\otimes\left(n+m-2r\right)}\simeq L^2\left(E^{n+m-2r},\lambda^{\otimes\left(n+m-2r\right)}\right)$
and
\begin{align*}
\left(f\otimes_r g\right)\left(t_1,\ldots,t_{n+m-2r}\right)
&=\int_{E^r}f\left(\tau_1,\ldots,\tau_r,t_1,\ldots,t_{n-r}\right)\\
&\quad\times g\left(\tau_1,\ldots,\tau_r,t_{n-r+1},\ldots,t_{n+m-2r}\right)
\lambda\left(d\tau_1\right)\cdots\lambda\left(d\tau_r\right).
\end{align*}

For a random vector $X$, $\mathcal L\left(X\right)$ denotes its law. For
probability measures $\alpha$ on $\R^n$ and $\beta$ on $\R^{n'}$,
$\alpha\otimes\beta$ is the product measure on $\R^{n+n'}$, and, for a
measurable map $T\colon\R^n\to\R^{n'}$, $T_\#\alpha$ denotes the
push-forward of $\alpha$ by $T$. On $\R^n$, $\abs{\cdot}$ and
$\left\langle\cdot,\cdot\right\rangle$ denote the Euclidean norm and inner
product. For a real $d\times e$ matrix $A=\left(a_{ij}\right)$, we write
$\norm{A}_{\mathrm{op}}$ for its operator norm and
\begin{equation*}
\norm{A}_{\ell^1}=\sum_{i,j}\abs{a_{ij}},
\qquad
\norm{A}_{\mathrm{HS}}=\left(\sum_{i,j}a_{ij}^2\right)^{1/2},
\qquad
\norm{A}_*=\sum_k\sigma_k\left(A\right),
\end{equation*}
where $\left(\sigma_k\left(A\right)\right)_k$ are the singular values of
$A$. We also write
$\left\langle A,B\right\rangle_{\mathrm{HS}}=\sum_{i,j}a_{ij}b_{ij}$. The
operator norm of a bounded linear map between Hilbert spaces is also
denoted by $\norm{\cdot}_{\mathrm{op}}$.

For $k\geq0$ and $n\geq1$, $C_b^k\left(\R^n\right)$ (respectively
$C_c^k\left(\R^n\right)$) is the space of $k$ times continuously
differentiable functions on $\R^n$ which are bounded together with their
derivatives up to order $k$ (respectively, which have compact support).
We write $\nabla h$ and $\nabla^2 h$ for the gradient and the Hessian of
$h$, $\norm{\cdot}_\infty$ for the supremum norm, and
\begin{equation*}
\operatorname{Lip}\left(\varphi\right)
=\sup_{x\neq y}\frac{\abs{\varphi\left(x\right)-\varphi\left(y\right)}}{\abs{x-y}}
\end{equation*}
for a map $\varphi$ between Euclidean spaces. For a function $h$ on
$\R^{d+e}=\R^d\times\R^e$, the variables are written $z=\left(x,y\right)$
with $x\in\R^d$ and $y\in\R^e$, and $\partial_{x_i y_j}^2h$ denote the
mixed second partial derivatives.

\subsection{Wiener chaos and Malliavin derivatives}\label{app}

Here we recall only the parts of Wiener chaos and Malliavin calculus
that are used below, and we refer to~\cite{N} for details. Let
$\left(W\left(h\right),h\in H\right)$ be an isonormal Gaussian process on
a probability space $\left(\Omega,\mathcal F,\mathbb P\right)$, that is,
a centered Gaussian family such that
\begin{equation*}
\E\left(W\left(h\right)W\left(h'\right)\right)=\left\langle h,h'\right\rangle_H,
\qquad h,h'\in H.
\end{equation*}
For $n\geq0$, let $\mathcal H_n$ denote the $n$th Hermite polynomial,
\begin{equation*}
\mathcal H_n\left(x\right)=\left(-1\right)^n\exp \left(\frac{x^2}{2}\right)
\frac{d^n}{dx^n}\exp \left(-\frac{x^2}{2}\right).
\end{equation*}
The $n$th Wiener chaos is the closed linear span in $L^2\left(\Omega\right)$ of
the random variables $\mathcal H_n\left(W\left(h\right)\right)$, $h\in H$,
$\norm{h}_H=1$. The multiple Wiener--It\^{o} integral $I_n$ of order $n$
with respect to $W$ is the linear isometry from $H^{\odot n}$, equipped
with the norm $\sqrt{n!}\norm{\cdot}_{H^{\otimes n}}$, onto the $n$th
Wiener chaos which satisfies
\begin{equation}
\label{eq:hermite-multiple-integral}
I_n\left(u^{\otimes n}\right)
=\norm{u}_H^n\mathcal H_n\left(\frac{W\left(u\right)}{\norm{u}_H}\right),
\qquad u\in H\setminus\left\{0\right\}
\end{equation}
(see~\cite[Section~1.1.2]{N}). For $f\in H^{\otimes n}$, we set
$I_n\left(f\right)=I_n\left(\widetilde f\right)$. Throughout the paper we
use the standard zeroth-order conventions
\begin{equation*}
H^{\otimes0}=H^{\odot0}=\R,\qquad
I_0\left(c\right)=c,\qquad
J^{\otimes0}=\operatorname{Id}_{\R}
\end{equation*}
for every linear map $J$ between Hilbert spaces. Moreover, for
$m,n\geq1$ and kernels of the corresponding orders,
\begin{equation*}
\E\left(I_n\left(f\right)I_m\left(g\right)\right)
=n!\left\langle\widetilde f,\widetilde g\right\rangle_{H^{\otimes n}}
\quad\text{if }m=n,
\qquad
\E\left(I_n\left(f\right)I_m\left(g\right)\right)
=0\quad\text{if }m\neq n,
\end{equation*}
and $\E\left(I_n\left(f\right)\right)=0$ for every $n\geq1$. When several
isonormal processes are involved, we write $I_n^X$ for the multiple
integral of order $n$ with respect to the isonormal process $X$.

The Malliavin derivative is first defined on smooth cylindrical
random variables. If
\begin{equation*}
F=\phi\left(W\left(h_1\right),\ldots,W\left(h_m\right)\right),
\qquad \phi\in C_b^\infty\left(\R^m\right),\quad h_1,\ldots,h_m\in H,
\end{equation*}
then
\begin{equation*}
DF=\sum_{k=1}^m
\partial_k\phi\left(W\left(h_1\right),\ldots,W\left(h_m\right)\right) h_k.
\end{equation*}
The operator $D$ is closable from $L^2\left(\Omega\right)$ into
$L^2\left(\Omega,H\right)$, and we still denote by $D$ its closure and by
$\mathbb D^{1,2}$ its domain. For $n\geq1$ and $f\in H^{\odot n}$, one has
$I_n\left(f\right)\in\mathbb D^{1,2}$ and
\begin{equation}
\label{eq:derivative-multiple-integral}
D I_n\left(f\right)=n I_{n-1}\left(f\left(\cdot,\star\right)\right),
\end{equation}
where the right-hand side is understood as an $H$-valued random
variable. Equivalently, for every $u\in H$,
\begin{equation*}
\left\langle D I_n\left(f\right),u\right\rangle_H
=n I_{n-1}\left(f\otimes_1 u\right).
\end{equation*}

We will make extensive use of the product formula for multiple
integrals: for $f\in H^{\odot n}$ and $g\in H^{\odot m}$,
\begin{equation}
\label{prod}
I_n\left(f\right)I_m\left(g\right) = \sum_{r=0}^{n\wedge m}r!\binom{n}{r}\binom{m}{r}
I_{m+n-2r}\left(f\otimes_r g\right).
\end{equation}

Finally, we record the compatibility of multiple integrals with
isometries, which will be used twice below.

\begin{lemma}
\label{lem:isometry-compatibility}
Let $J\colon H\to K$ be a linear isometry into a real separable Hilbert
space $K$, and let $Z$ be an isonormal Gaussian process over $K$. Then
$W^J\left(u\right)=Z\left(Ju\right)$, $u\in H$, defines an isonormal
Gaussian process over $H$, and for every $p\geq1$ and every
$f\in H^{\odot p}$,
\begin{equation}
\label{eq:functoriality-multiple-integrals}
I_p^{W^J}\left(f\right)=I_p^Z\left(J^{\otimes p}f\right).
\end{equation}
\end{lemma}

\begin{proof}
Since $J$ is an isometry,
$\E\left(W^J\left(u\right)W^J\left(v\right)\right)=\left\langle Ju,Jv\right\rangle_K=\left\langle u,v\right\rangle_H$,
so that $W^J$ is an isonormal Gaussian process over $H$. If
$f=u^{\otimes p}$ with $u\neq0$, then \eqref{eq:hermite-multiple-integral}
gives
\begin{equation*}
I_p^{W^J}\left(u^{\otimes p}\right)
=\norm{u}_H^p
\mathcal H_p \left(\frac{W^J\left(u\right)}{\norm{u}_H}\right)
=\norm{Ju}_K^p
\mathcal H_p \left(\frac{Z\left(Ju\right)}{\norm{Ju}_K}\right)
=I_p^Z\left(\left(Ju\right)^{\otimes p}\right),
\end{equation*}
because $\norm{Ju}_K=\norm{u}_H$ and $W^J\left(u\right)=Z\left(Ju\right)$.
The case $u=0$ is trivial. By multilinearity and polarization, the
identity extends to finite linear combinations of elementary symmetric
tensors, and the general case follows by density of such tensors in
$H^{\odot p}$, since $J^{\otimes p}$ is an isometry and multiple
integrals are isometries.
\end{proof}

\subsection{Independence criteria and the independence defect}\label{sec:indep}

We keep the notation of Subsection~\ref{app}. We start by recalling
some results concerning the independence criteria for multiple
stochastic integrals.

\begin{theorem}[\cite{UZ89,RS94,NR}]
\label{tt1}
Let $p,q\geq 1$, $f\in H^{\odot p}$ and
$g\in H^{\odot q}$. The following are equivalent:
\begin{enumerate}[label=\textup{(\roman*)},leftmargin=*]
\item $I_p\left(f\right)$ and $I_q\left(g\right)$ are independent.
\item $f\otimes_1 g=0$ in $H^{\otimes\left(p+q-2\right)}$.
\item $\Cov\left(I_p\left(f\right)^2,I_q\left(g\right)^2\right)=0$.
\item $f\otimes_r g=0$ for all $r=1,\ldots,p\wedge q$.
\end{enumerate}
\end{theorem}

The equivalence between \textup{(i)} and \textup{(ii)} is the
\"{U}st\"{u}nel--Zakai criterion~\cite{UZ89} (see also~\cite{Ka91}),
and the equivalence between \textup{(i)} and \textup{(iii)} was observed
by Rosi\'{n}ski and Samorodnitsky~\cite{RS94}. The equivalence between
\textup{(ii)} and \textup{(iv)} is elementary: since $f$ and $g$ are
symmetric, for $r\geq2$ the contraction $f\otimes_r g$ is obtained from
$f\otimes_1 g$ by contracting $r-1$ further pairs of variables.

\begin{definition}[Independence defect]
\label{def:defect}
Let $p,q\geq1$, $f\in H^{\odot p}$ and $g\in H^{\odot q}$. The
\emph{independence defect} of the pair
$\left(I_p\left(f\right),I_q\left(g\right)\right)$ is
\begin{equation*}
\Delta_{p,q}\left(f,g\right)
=\Cov\left(I_p\left(f\right)^2,I_q\left(g\right)^2\right).
\end{equation*}
For vectors $\mathbb F$ and $\mathbb G$ as in \eqref{eq:FG-vectors}, the
\emph{total independence defect} is
\begin{equation}
\label{eq:Delta-total-new}
\boldsymbol\Delta\left(\mathbf f,\mathbf g\right)
=\sum_{i=1}^d\sum_{j=1}^e
\Delta_{p_i,q_j}\left(f_i,g_j\right).
\end{equation}
\end{definition}

The terminology is justified by Theorem~\ref{tt1}, according to which
$\Delta_{p,q}\left(f,g\right)=0$ if and only if $I_p\left(f\right)$ and
$I_q\left(g\right)$ are independent. The independence defect can be
computed explicitly in terms of the contractions.

\begin{lemma}[{\cite[proof of Theorem~3.4]{NR}}]
\label{lem:NR}
Let $F=I_p\left(f\right)$, $G=I_q\left(g\right)$ with $f\in H^{\odot p}$,
$g\in H^{\odot q}$. Then $\Delta_{p,q}\left(f,g\right)\geq 0$,
\begin{equation}
\label{eq:NR-formula}
\Delta_{p,q}\left(f,g\right)
= p! q!\sum_{r=1}^{p\wedge q}
\tbinom{p}{r}\tbinom{q}{r}
\norm{f\otimes_r g}^2
+ \sum_{r=1}^{p\wedge q}
\left(r!\right)^2\tbinom{p}{r}^2\tbinom{q}{r}^2
\left(p+q-2r\right)!
\norm{f\widetilde\otimes_r g}^2,
\end{equation}
and
\begin{equation*}
\Delta_{p,q}\left(f,g\right)
\geq \max_{r=1,\ldots,p\wedge q}\norm{f\otimes_r g}^2.
\end{equation*}
\end{lemma}

The following result, due to \"{U}st\"{u}nel and
Zakai~\cite[Proposition~6]{UZ89} (see also~\cite[Equation~(1.4)]{NR}),
extends the \"{U}st\"{u}nel--Zakai criterion to blocks of multiple
integrals.

\begin{theorem}
\label{cor:UZ-vector}
Let $\mathbb F$ and $\mathbb G$ be as in \eqref{eq:FG-vectors}. Then
$\mathbb F$ and $\mathbb G$ are independent if and only if
\begin{equation*}
f_i\otimes_1 g_j=0
\quad\text{in }
H^{\otimes\left(p_i+q_j-2\right)},
\qquad
i=1,\ldots,d,\quad j=1,\ldots,e.
\end{equation*}
\end{theorem}

Combining Theorems~\ref{tt1} and~\ref{cor:UZ-vector} with
Lemma~\ref{lem:NR}, we see that
$\boldsymbol\Delta\left(\mathbf f,\mathbf g\right)\geq0$, with equality
if and only if $\mathbb F$ and $\mathbb G$ are independent.

\subsection{Distances between probability measures}\label{sec:distances}

We now define the three distances used in the paper. Throughout this
subsection, $n\geq1$.

\medskip\noindent\emph{The smooth Wasserstein distance.}
For $h\in C_b^2\left(\R^n\right)$, set
\begin{equation}
\label{eq:d2norm-new}
 \norm{h}_2=\max_{\abs{\alpha}\leq2}\norm{\partial^\alpha h}_\infty,
\end{equation}
where the maximum runs over all multi-indices $\alpha\in\N^n$ with
$\abs{\alpha}\leq2$. Concretely, $\norm{h}_2$ is the maximum over all
partial derivatives of $h$ of order at most two (i.e.\ $h$ itself,
all first-order partial derivatives, and all second-order partial
derivatives) of their sup-norm.
This supremum norm is equivalent, in each fixed dimension, to the sum
norm often used on $C_b^2\left(\R^n\right)$, but it is more natural
for the estimate below because it controls every mixed second
derivative by the same quantity without introducing an artificial
factor depending on the number of derivatives. For probability measures
$\mu,\nu$ on $\R^n$, define
\begin{equation}
\label{eq:d2def-new}
 d_2\left(\mu,\nu\right)
 =\sup\left\{
 \abs{\int h d\mu-\int h d\nu}:
 h\in C_b^2\left(\R^n\right),\ \norm{h}_2\leq1
 \right\}.
\end{equation}

\medskip\noindent\emph{Wasserstein distances.}
For $r\geq1$, let
\begin{equation*}
 \mathcal P_r\left(\R^n\right)
 =\left\{\alpha\text{ probability measure on }\R^n:
 \int_{\R^n}\abs{x}^r \alpha\left(dx\right)<\infty\right\}.
\end{equation*}
If $\alpha,\beta\in\mathcal P_r\left(\R^n\right)$, denote by
$\Pi\left(\alpha,\beta\right)$ the set of couplings of $\alpha$ and $\beta$, and
define
\begin{equation*}
 W_r\left(\alpha,\beta\right)
 =\left(
 \inf_{\pi\in\Pi\left(\alpha,\beta\right)}
 \int_{\R^n\times\R^n}\abs{x-y}^r \pi\left(dx,dy\right)
 \right)^{1/r}.
\end{equation*}
We shall use two standard consequences of this definition. First, for
$\alpha,\beta\in\mathcal P_1\left(\R^n\right)$, the
Kantorovich--Rubinstein duality formula reads
\begin{equation}
\label{eq:KR-duality}
 W_1\left(\alpha,\beta\right)
 =\sup_{\operatorname{Lip}\left(\varphi\right)\leq1}
 \abs{\int\varphi d\alpha-\int\varphi d\beta}.
\end{equation}
Second, if $T \colon \R^n\to\R^{n'}$ is $L$-Lipschitz, then for
$r\geq1$
\begin{equation}
\label{eq:Wp-Lipschitz-pushforward}
 W_r\left(T_\#\alpha,T_\#\beta\right)
 \leq L W_r\left(\alpha,\beta\right).
\end{equation}
Indeed, the push-forward of any $\pi\in\Pi\left(\alpha,\beta\right)$ by
$\left(x,y\right)\mapsto\left(T\left(x\right),T\left(y\right)\right)$ is a coupling of $T_\#\alpha$ and $T_\#\beta$,
and its transportation cost is at most $L^r$ times the cost of $\pi$.
We shall also use the elementary monotonicity
\begin{equation}
\label{eq:W1-W2-monotonicity}
 W_1\left(\alpha,\beta\right)\leq W_2\left(\alpha,\beta\right),
 \qquad \alpha,\beta\in\mathcal P_2\left(\R^n\right),
\end{equation}
which follows from Cauchy--Schwarz for every coupling and then from
taking the infimum.

\medskip\noindent\emph{The second Zolotarev distance.}
For two measures $\alpha,\beta\in\mathcal P_2\left(\R^n\right)$ having the
same mean, define
\begin{equation}
\label{eq:Z2-def}
 Z_2\left(\alpha,\beta\right)
 =\sup\left\{
 \abs{\int_{\R^n}u d\alpha-
       \int_{\R^n}u d\beta}:
 u\in C^{1,1}\left(\R^n\right),\
 \operatorname{Lip}\left(\nabla u\right)\leq1
 \right\}.
\end{equation}
Here $C^{1,1}\left(\R^n\right)$ denotes the class of continuously
differentiable functions whose gradient is globally Lipschitz, and
\begin{equation*}
 \operatorname{Lip}\left(\nabla u\right)
 =\sup_{x\neq y}
 \frac{\abs{\nabla u\left(x\right)-\nabla u\left(y\right)}}{\abs{x-y}}.
\end{equation*}
The absolute value in \eqref{eq:Z2-def} can equivalently be omitted,
since the admissible class is symmetric under $u\mapsto-u$. If the
means of $\alpha$ and $\beta$ are different, affine functions make
the corresponding supremum infinite. Thus the equal-mean
condition is the natural domain on which $Z_2$ is finite.

We shall use the following sharp comparison theorem.

\begin{theorem}[{Bo{\l}botowski--Bouchitt\'e~\cite[Theorem~3.1]{BB26}}]
\label{thm:BB}
For every $n\geq1$ and every $\alpha,\beta\in\mathcal P_2\left(\R^n\right)$,
\begin{equation}
\label{eq:BB-lower}
 \frac14 W_2\left(\alpha,\beta\right)^2\leq Z_2\left(\alpha,\beta\right),
\end{equation}
with the convention $Z_2\left(\alpha,\beta\right)=+\infty$ when the means do
not coincide. The constant $1/4$ is optimal in every dimension.
\end{theorem}

\section{Gaussian interpolation and the cross-gradient estimate}\label{sec:Gaussian_interpolation}

This section contains the two main tools of the paper. After recording
some elementary properties of the contraction quantities introduced in
Subsection~\ref{sec:main-results}, we establish the Gaussian
interpolation identity (Lemma~\ref{lem:interpolation-identity}), which
expresses the difference
$\E\left(h\left(\mathbb F,\mathbb G\right)\right)-\int h d\left(\mathcal L\left(\mathbb F\right)\otimes\mathcal L\left(\mathbb G\right)\right)$
as an integral of cross Malliavin inner products.
The key estimate, controlling those inner products in terms of the
cross-contractions $\norm{f_i\otimes_r g_j}$ via the product formula,
is Lemma~\ref{lem:cross-malliavin}. Finally,
Lemma~\ref{lem:interpolation-bounded-hessian} extends the interpolation
identity to test functions with bounded Hessian, as needed for the
Wasserstein bounds. Throughout this section, $\mathbb F$ and
$\mathbb G$ are as in \eqref{eq:FG-vectors}.

\subsection{Cross-contraction quantities}\label{sec:contraction-quantities}

Setting $r=\ell-1$ in \eqref{eq:A-kappa}, we obtain the equivalent
expression
\begin{equation}
\label{eq:Adef}
\mathcal A_{p,q}\left(f,g\right)^2
=p^2q^2\sum_{r=0}^{\left(p-1\right)\wedge\left(q-1\right)}
\left(r!\right)^2\binom{p-1}{r}^2\binom{q-1}{r}^2
\left(p+q-2-2r\right)!
\norm{f\otimes_{r+1}g}^2,
\end{equation}
which is the form in which $\mathcal A_{p,q}$ appears in the proof of
Lemma~\ref{lem:cross-malliavin}. Since the set of indices is finite and
every $\kappa_{p,q,\ell}$ is strictly positive, if
\begin{equation*}
c_{p,q}^-=\min_{1\leq\ell\leq p\wedge q}\kappa_{p,q,\ell},
\end{equation*}
then
\begin{equation}
\label{eq:A-two-sided-equivalence}
c_{p,q}^- \mathfrak d_{p,q}\left(f,g\right)
\leq \mathcal A_{p,q}\left(f,g\right)
\leq c_{p,q}^+ \mathfrak d_{p,q}\left(f,g\right).
\end{equation}
Thus $\mathcal A_{p,q}$ and $\mathfrak d_{p,q}$ vanish simultaneously.
In view of Theorem~\ref{tt1}, this occurs precisely when
$f\otimes_1g=0$.

The Nourdin--Rosi\'{n}ski identity \eqref{eq:NR-formula} relates these
quantities to the independence defect. Its first sum gives
\begin{equation}
\label{eq:D-vs-Delta}
\mathfrak d_{p,q}\left(f,g\right)
\leq \frac{1}{\sqrt{p! q!}}
\sqrt{\Delta_{p,q}\left(f,g\right)}.
\end{equation}
Applying \eqref{eq:D-vs-Delta} to each pair $\left(f_i,g_j\right)$ and
using the Cauchy--Schwarz inequality, we obtain
\begin{equation}
\label{eq:D-vs-totalDelta}
\mathfrak D\left(\mathbf f,\mathbf g\right)
\leq
\left(\sum_{i=1}^d\sum_{j=1}^e\frac{1}{p_i! q_j!}\right)^{1/2}
\sqrt{\boldsymbol\Delta\left(\mathbf f,\mathbf g\right)}.
\end{equation}

\begin{remark}
\label{rmk:equivalences}
The bound \eqref{eq:D-vs-Delta} can be reversed. Using
$\norm{f\widetilde\otimes_r g}\leq\norm{f\otimes_r g}$ in
\eqref{eq:NR-formula}, we obtain, with
\begin{equation*}
C_{p,q}^{\Delta}
=\max_{1\leq r\leq p\wedge q}
\left(
p! q!\binom pr\binom qr
+\left(r!\right)^2\binom pr^2\binom qr^2\left(p+q-2r\right)!
\right)^{1/2},
\end{equation*}
the inequality
\begin{equation}
\label{eq:Delta-vs-D-pair}
\sqrt{\Delta_{p,q}\left(f,g\right)}
\leq C_{p,q}^{\Delta} \mathfrak d_{p,q}\left(f,g\right).
\end{equation}
Together with \eqref{eq:A-two-sided-equivalence} and
\eqref{eq:D-vs-Delta}, this shows that, for fixed $p,q$, the three
quantities $\mathcal A_{p,q}\left(f,g\right)$,
$\mathfrak d_{p,q}\left(f,g\right)$ and
$\sqrt{\Delta_{p,q}\left(f,g\right)}$ are equivalent, with constants
depending only on the chaos orders. Since all norms on $\R^{d\times e}$
are equivalent, it follows that, for fixed block dimensions and chaos
orders, $\norm{\mathbf A\left(\mathbf f,\mathbf g\right)}_{\ell^1}$,
$\norm{\mathbf A\left(\mathbf f,\mathbf g\right)}_{\mathrm{HS}}$,
$\mathfrak D\left(\mathbf f,\mathbf g\right)$ and
$\sqrt{\boldsymbol\Delta\left(\mathbf f,\mathbf g\right)}$ are
equivalent as well.
\end{remark}

\subsection{The interpolation identity}

Let $W'$ and $W''$ be isonormal Gaussian processes over $H$ such that
$W$, $W'$ and $W''$ are independent (this can always be achieved by
enlarging the underlying probability space). For $s\in\left[0,1\right]$, set
\begin{equation}
\label{eq:smartpath-noises}
 W_s^{\left(1\right)}\left(u\right)=\sqrt{s} W\left(u\right)+\sqrt{1-s} W'\left(u\right),
 \qquad
 W_s^{\left(2\right)}\left(u\right)=\sqrt{s} W\left(u\right)+\sqrt{1-s} W''\left(u\right),
 \qquad u\in H.
\end{equation}
Then each $W_s^{\left(a\right)}$, $a\in\left\{1,2\right\}$, is an isonormal process over $H$ and
\begin{equation*}
 \E\left(W_s^{\left(1\right)}\left(u\right)W_s^{\left(2\right)}\left(v\right)\right)
 =s\left\langle u,v\right\rangle_H,
 \qquad u,v\in H.
\end{equation*}
For $i=1,\ldots,d$ and $j=1,\ldots,e$, define
\begin{equation*}
 F_{i,s}=I_{p_i}^{W_s^{\left(1\right)}}\left(f_i\right),
 \qquad
 G_{j,s}=I_{q_j}^{W_s^{\left(2\right)}}\left(g_j\right),
\end{equation*}
and set $\mathbb F_s=\left(F_{1,s},\ldots,F_{d,s}\right)$ and
$\mathbb G_s=\left(G_{1,s},\ldots,G_{e,s}\right)$.
Since $W_1^{\left(1\right)}=W_1^{\left(2\right)}=W$, while
$W_0^{\left(1\right)}=W'$ and $W_0^{\left(2\right)}=W''$ are independent,
\begin{equation}
\label{eq:endpoint-laws}
 \left(\mathbb F_1,\mathbb G_1\right)=\left(\mathbb F,\mathbb G\right),
 \qquad
 \mathcal L\left(\mathbb F_0,\mathbb G_0\right)
 =\mathcal L\left(\mathbb F\right)\otimes\mathcal L\left(\mathbb G\right).
\end{equation}
For a fixed value of $s$, the process $W_s^{\left(1\right)}$ is, by
itself, an isonormal Gaussian process over $H$. Hence, if
\begin{equation*}
 X=\phi\left(W_s^{\left(1\right)}\left(u_1\right),\ldots,W_s^{\left(1\right)}\left(u_m\right)\right),
 \qquad \phi\in C_b^\infty\left(\R^m\right),\quad u_1,\ldots,u_m\in H,
\end{equation*}
we define its \emph{intrinsic Malliavin gradient with respect to the
first marginal process} by
\begin{equation*}
 D^{\left(1\right)}X
 =\sum_{k=1}^m
 \partial_k\phi\left(W_s^{\left(1\right)}\left(u_1\right),\ldots,W_s^{\left(1\right)}\left(u_m\right)\right)u_k
 \in H.
\end{equation*}
The operator $D^{\left(2\right)}$ is defined in exactly the same way for
functionals of $W_s^{\left(2\right)}$. These operators depend on $s$
through $W_s^{\left(1\right)}$ and $W_s^{\left(2\right)}$, but we do not
indicate this dependence in the notation. In particular, for multiple integrals,
\begin{equation}
\label{eq:derivatives-smartpath}
 D^{\left(1\right)}F_{i,s}=p_i I_{p_i-1}^{W_s^{\left(1\right)}}\left(f_i\left(\cdot,\star\right)\right),
 \qquad
 D^{\left(2\right)}G_{j,s}=q_j I_{q_j-1}^{W_s^{\left(2\right)}}\left(g_j\left(\cdot,\star\right)\right).
\end{equation}
Equivalently, for every $u\in H$,
\begin{equation*}
 \left\langle D^{\left(1\right)}F_{i,s},u\right\rangle_H
 =p_i I_{p_i-1}^{W_s^{\left(1\right)}}\left(f_i\otimes_1u\right),
 \qquad
 \left\langle D^{\left(2\right)}G_{j,s},u\right\rangle_H
 =q_j I_{q_j-1}^{W_s^{\left(2\right)}}\left(g_j\otimes_1u\right).
\end{equation*}

We first record the elementary finite-dimensional Gaussian
interpolation formula underlying the argument.

\begin{lemma}
\label{lem:finite-gaussian-interpolation}
Let $N\geq1$, let $\zeta,\zeta',\zeta''$ be independent standard Gaussian
vectors in $\R^N$, and define, for $s\in\left[0,1\right]$,
\begin{equation*}
 X_s=\sqrt{s}\zeta+\sqrt{1-s}\zeta',
 \qquad
 Y_s=\sqrt{s}\zeta+\sqrt{1-s}\zeta''.
\end{equation*}
Then
\begin{equation*}
 \E\left(X_sX_s^{\top}\right)=\operatorname{Id}_{\R^N},\qquad
 \E\left(Y_sY_s^{\top}\right)=\operatorname{Id}_{\R^N},\qquad
 \E\left(X_sY_s^{\top}\right)=s\operatorname{Id}_{\R^N}.
\end{equation*}
Let $\Psi\in C^2\left(\R^N\times\R^N\right)$, with variables
$\left(\xi,\eta\right)\in\R^N\times\R^N$, and assume that $\Psi$ together
with its first two derivatives has at most polynomial growth. Then, for
$s\in\left(0,1\right)$,
\begin{equation}
\label{eq:finite-gaussian-interpolation}
 \frac{d}{ds}\E\left(\Psi\left(X_s,Y_s\right)\right)
 =\sum_{k=1}^N\E\left(\partial_{\xi_k\eta_k}^2\Psi\left(X_s,Y_s\right)\right).
\end{equation}
The same derivative formula holds for any pair $\left(X_s,Y_s\right)$ of
centered Gaussian vectors with the three covariance matrices displayed above,
since a centered Gaussian law is determined by its covariance matrix.
\end{lemma}

\begin{proof}
For $s\in\left(0,1\right)$, differentiation under the expectation is justified by
the polynomial growth assumption and Gaussian integrability. More
explicitly, on every compact interval $\left[s_0,s_1\right]\subset\left(0,1\right)$ the
coefficients $s^{-1/2}$ and $\left(1-s\right)^{-1/2}$ are bounded, while all
moments of $\left(\zeta,\zeta',\zeta''\right)$ are finite. The polynomial-growth bound
therefore provides an integrable dominating random variable, uniformly
in $s\in\left[s_0,s_1\right]$. Differentiating, we obtain
\begin{align*}
 \frac{d}{ds}\E\left(\Psi\left(X_s,Y_s\right)\right)
 &=\frac{1}{2\sqrt{s}}\sum_{k=1}^N
 \E\left(\zeta_k\left(\partial_{\xi_k}\Psi+\partial_{\eta_k}\Psi\right)
 \left(X_s,Y_s\right)\right)\\
 &\quad-\frac{1}{2\sqrt{1-s}}\sum_{k=1}^N
 \E\left(\zeta'_k\partial_{\xi_k}\Psi\left(X_s,Y_s\right)
 +\zeta''_k\partial_{\eta_k}\Psi\left(X_s,Y_s\right)\right).
\end{align*}
Gaussian integration by parts with respect to $\zeta,\zeta',\zeta''$ yields,
for each $k$,
\begin{align*}
 \E\left(\zeta_k\partial_{\xi_k}\Psi\left(X_s,Y_s\right)\right)
 &=\sqrt{s}\E\left(\partial_{\xi_k\xi_k}^2\Psi\left(X_s,Y_s\right)\right)
 +\sqrt{s}\E\left(\partial_{\xi_k\eta_k}^2\Psi\left(X_s,Y_s\right)\right),\\
 \E\left(\zeta'_k\partial_{\xi_k}\Psi\left(X_s,Y_s\right)\right)
 &=\sqrt{1-s}\E\left(\partial_{\xi_k\xi_k}^2\Psi\left(X_s,Y_s\right)\right),
\end{align*}
and similarly
\begin{align*}
 \E\left(\zeta_k\partial_{\eta_k}\Psi\left(X_s,Y_s\right)\right)
 &=\sqrt{s}\E\left(\partial_{\xi_k\eta_k}^2\Psi\left(X_s,Y_s\right)\right)
 +\sqrt{s}\E\left(\partial_{\eta_k\eta_k}^2\Psi\left(X_s,Y_s\right)\right),\\
 \E\left(\zeta''_k\partial_{\eta_k}\Psi\left(X_s,Y_s\right)\right)
 &=\sqrt{1-s}\E\left(\partial_{\eta_k\eta_k}^2\Psi\left(X_s,Y_s\right)\right).
\end{align*}
The pure second-derivative terms cancel, leaving precisely
\eqref{eq:finite-gaussian-interpolation}. The same domination on every
$\left[s_0,s_1\right]\subset\left(0,1\right)$, together with continuity of the derivatives of
$\Psi$, shows that the right-hand side of
\eqref{eq:finite-gaussian-interpolation} is continuous, hence integrable,
on $\left[s_0,s_1\right]$. Thus the differential identity may be integrated over any
compact subinterval of $\left(0,1\right)$, as will be done below.
\end{proof}

\begin{lemma}[Interpolation identity]
\label{lem:interpolation-identity}
Let $h\in C_b^2\left(\R^{d+e}\right)$, whose variables we write as
$\left(x,y\right)\in\R^d\times\R^e$. Then the map
\begin{equation*}
 \Phi_h\left(s\right)=\E\left(h\left(\mathbb F_s,\mathbb G_s\right)\right),\qquad 0\leq s\leq1,
\end{equation*}
is absolutely continuous and
\begin{equation}
\label{eq:interpolation-identity}
 \E\left(h\left(\mathbb F,\mathbb G\right)\right)
 -\E\left(h\left(\mathbb F_0,\mathbb G_0\right)\right)
 =\sum_{i=1}^d\sum_{j=1}^e\int_0^1
 \E\left(
 \partial_{x_i y_j}^2h\left(\mathbb F_s,\mathbb G_s\right)
 \left\langle D^{\left(1\right)}F_{i,s},D^{\left(2\right)}G_{j,s}\right\rangle_H
 \right)ds.
\end{equation}
In particular, by \eqref{eq:endpoint-laws}, the left-hand side equals
\begin{equation*}
 \E\left(h\left(\mathbb F,\mathbb G\right)\right)
 -\int h d\left(\mathcal L\left(\mathbb F\right)\otimes\mathcal L\left(\mathbb G\right)\right).
\end{equation*}
\end{lemma}

\begin{proof}
We divide the proof into three steps.  The first one establishes the
identity for finite-rank kernels.  The second one justifies the passage
to general kernels.  The last one treats the endpoints $s=0$ and
$s=1$.

\medskip
\noindent\emph{Step 1: finite-rank case.}
Let $\left(e_k\right)_{k\geq1}$ be an orthonormal basis of $H$, let $P_N$ denote
the orthogonal projection onto
$H_N=\operatorname{span}\left\{e_1,\ldots,e_N\right\}$, and set
\begin{equation*}
 f_i^{\left(N\right)}=P_N^{\otimes p_i}f_i,
 \qquad
 g_j^{\left(N\right)}=P_N^{\otimes q_j}g_j.
\end{equation*}
We denote by $F_{i,s}^{\left(N\right)}$, $G_{j,s}^{\left(N\right)}$ and by
$\mathbb F_s^{\left(N\right)}$, $\mathbb G_s^{\left(N\right)}$ the corresponding multiple
integrals and vectors.  Since the kernels are now supported by the
finite-dimensional space $H_N$, there exist polynomials
$\phi_i^{\left(N\right)},\psi_j^{\left(N\right)} \colon \R^N\to\R$ such that
\begin{equation*}
 F_{i,s}^{\left(N\right)}=\phi_i^{\left(N\right)}\left(X_s^{\left(N\right)}\right),
 \qquad
 G_{j,s}^{\left(N\right)}=\psi_j^{\left(N\right)}\left(Y_s^{\left(N\right)}\right),
\end{equation*}
where
\begin{equation*}
 X_s^{\left(N\right)}=\left(W_s^{\left(1\right)}\left(e_1\right),\ldots,W_s^{\left(1\right)}\left(e_N\right)\right),
 \qquad
 Y_s^{\left(N\right)}=\left(W_s^{\left(2\right)}\left(e_1\right),\ldots,W_s^{\left(2\right)}\left(e_N\right)\right).
\end{equation*}
The pair $\left(X_s^{\left(N\right)},Y_s^{\left(N\right)}\right)$ satisfies the assumptions of
Lemma~\ref{lem:finite-gaussian-interpolation}.  We hence apply that lemma to
\begin{equation*}
 \Psi_N\left(\xi,\eta\right)=h\left(\phi_1^{\left(N\right)}\left(\xi\right),\ldots,\phi_d^{\left(N\right)}\left(\xi\right),
 \psi_1^{\left(N\right)}\left(\eta\right),\ldots,\psi_e^{\left(N\right)}\left(\eta\right)\right),
 \qquad \xi,\eta\in\R^N.
\end{equation*}
The assumptions on $\Psi_N$ are satisfied because $h$ and its first two
derivatives are bounded whereas the $\phi_i^{\left(N\right)}$ and $\psi_j^{\left(N\right)}$ are
polynomials.

We now compute the mixed derivative occurring in
\eqref{eq:finite-gaussian-interpolation}.  Since $\phi_i^{\left(N\right)}$ depends only on $\xi$
and $\psi_j^{\left(N\right)}$ only on $\eta$, the chain rule gives, with
$\phi^{\left(N\right)}=\left(\phi_1^{\left(N\right)},\ldots,\phi_d^{\left(N\right)}\right)$ and
$\psi^{\left(N\right)}=\left(\psi_1^{\left(N\right)},\ldots,\psi_e^{\left(N\right)}\right)$,
\begin{equation*}
 \partial_{\xi_k\eta_k}^2\Psi_N\left(\xi,\eta\right)
 =\sum_{i=1}^d\sum_{j=1}^e
 \partial_{x_i y_j}^2h\left(\phi^{\left(N\right)}\left(\xi\right),\psi^{\left(N\right)}\left(\eta\right)\right)
 \partial_{\xi_k}\phi_i^{\left(N\right)}\left(\xi\right)\partial_{\eta_k}\psi_j^{\left(N\right)}\left(\eta\right).
\end{equation*}
Moreover, these identities are exactly the finite-dimensional
definition of the intrinsic Malliavin gradients. Namely, since
$X_{s,k}^{\left(N\right)}=W_s^{\left(1\right)}\left(e_k\right)$ and
$F_{i,s}^{\left(N\right)}=\phi_i^{\left(N\right)}\left(X_s^{\left(N\right)}\right)$, the definition of $D^{\left(1\right)}$ gives
\begin{equation*}
 D^{\left(1\right)}F_{i,s}^{\left(N\right)}
 =\sum_{\ell=1}^N
 \partial_{\xi_\ell}\phi_i^{\left(N\right)}\left(X_s^{\left(N\right)}\right)e_\ell.
\end{equation*}
Taking the scalar product with $e_k$ therefore yields
\begin{equation*}
 \partial_{\xi_k}\phi_i^{\left(N\right)}\left(X_s^{\left(N\right)}\right)
 =\left\langle D^{\left(1\right)}F_{i,s}^{\left(N\right)},e_k\right\rangle_H.
\end{equation*}
Similarly,
\begin{equation*}
 D^{\left(2\right)}G_{j,s}^{\left(N\right)}
 =\sum_{\ell=1}^N
 \partial_{\eta_\ell}\psi_j^{\left(N\right)}\left(Y_s^{\left(N\right)}\right)e_\ell,
\end{equation*}
and hence
\begin{equation*}
 \partial_{\eta_k}\psi_j^{\left(N\right)}\left(Y_s^{\left(N\right)}\right)
 =\left\langle D^{\left(2\right)}G_{j,s}^{\left(N\right)},e_k\right\rangle_H.
\end{equation*}
Because both gradients take values in $H_N$, summing over
$k=1,\ldots,N$ yields
\begin{equation*}
 \sum_{k=1}^N
 \partial_{\xi_k}\phi_i^{\left(N\right)}\left(X_s^{\left(N\right)}\right)
 \partial_{\eta_k}\psi_j^{\left(N\right)}\left(Y_s^{\left(N\right)}\right)
 =\left\langle D^{\left(1\right)}F_{i,s}^{\left(N\right)},D^{\left(2\right)}G_{j,s}^{\left(N\right)}\right\rangle_H.
\end{equation*}
Hence, for $s\in\left(0,1\right)$,
\begin{equation*}
\begin{split}
 \frac{d}{ds}\E\left(h\left(\mathbb F_s^{\left(N\right)},\mathbb G_s^{\left(N\right)}\right)\right)
 =\sum_{i=1}^d\sum_{j=1}^e
 \E\left(
 \partial_{x_i y_j}^2h\left(\mathbb F_s^{\left(N\right)},\mathbb G_s^{\left(N\right)}\right)
 \left\langle D^{\left(1\right)}F_{i,s}^{\left(N\right)},
 D^{\left(2\right)}G_{j,s}^{\left(N\right)}\right\rangle_H
 \right).
\end{split}
\end{equation*}
Fix $0<s_0<s_1<1$.  Integrating this identity between $s_0$ and $s_1$ gives
\begin{equation}
\label{eq:finite-integrated-interpolation}
 \E\left(h\left(\mathbb F_{s_1}^{\left(N\right)},\mathbb G_{s_1}^{\left(N\right)}\right)\right)
 -\E\left(h\left(\mathbb F_{s_0}^{\left(N\right)},\mathbb G_{s_0}^{\left(N\right)}\right)\right)
 =\sum_{i=1}^d\sum_{j=1}^e\int_{s_0}^{s_1} R_{ij}^{\left(N\right)}\left(s\right) ds,
\end{equation}
where
\begin{equation*}
 R_{ij}^{\left(N\right)}\left(s\right)
 =\E\left(
 \partial_{x_i y_j}^2h\left(\mathbb F_s^{\left(N\right)},\mathbb G_s^{\left(N\right)}\right)
 Q_{ij,s}^{\left(N\right)}\right),
\end{equation*}
with
\begin{equation*}
 Q_{ij,s}^{\left(N\right)}
 =\left\langle D^{\left(1\right)}F_{i,s}^{\left(N\right)},D^{\left(2\right)}G_{j,s}^{\left(N\right)}\right\rangle_H.
\end{equation*}

\medskip
\noindent\emph{Step 2: passage to arbitrary kernels.}
We first record explicitly the convergences that will be used.  Since
$P_N\to\operatorname{Id}_H$ strongly and finite linear combinations of elementary
tensors are dense in every Hilbert tensor power,
\begin{equation*}
 \norm{f_i^{\left(N\right)}-f_i}_{H^{\otimes p_i}}\longrightarrow0,
 \qquad
 \norm{g_j^{\left(N\right)}-g_j}_{H^{\otimes q_j}}\longrightarrow0.
\end{equation*}
For every $s$, $W_s^{\left(1\right)}$ is an isonormal process over $H$.
Therefore the multiple-integral isometry gives the exact identity
\begin{equation}
\label{eq:L2-kernel-approx-F}
 \E\left(\abs{F_{i,s}^{\left(N\right)}-F_{i,s}}^2\right)
 =p_i! \norm{f_i^{\left(N\right)}-f_i}^2.
\end{equation}
The right-hand side does not depend on $s$.  Consequently,
\begin{equation*}
 \sup_{0\leq s\leq1}
 \norm{F_{i,s}^{\left(N\right)}-F_{i,s}}_{L^2\left(\Omega\right)}\longrightarrow0.
\end{equation*}
Exactly the same argument gives
\begin{equation}
\label{eq:L2-kernel-approx-G}
 \sup_{0\leq s\leq1}
 \norm{G_{j,s}^{\left(N\right)}-G_{j,s}}_{L^2\left(\Omega\right)}\longrightarrow0.
\end{equation}

The Malliavin gradients converge as well.  If
$u\in H^{\odot p}$, the derivative formula and the isometry of
multiple integrals imply
\begin{equation}
\label{eq:gradient-isometry-chaos}
 \E\left(\norm{D I_p\left(u\right)}_H^2\right)
 =p^2\left(p-1\right)! \norm{u}^2
 =p p! \norm{u}^2.
\end{equation}
Indeed, this follows by expanding the $H$-norm in an orthonormal basis
and using Parseval's identity in the contracted variable.  Applying
\eqref{eq:gradient-isometry-chaos} to
$u=f_i^{\left(N\right)}-f_i$ and to the first marginal process yields
\begin{equation}
\label{eq:gradient-approx-F}
 \sup_{0\leq s\leq1}
 \norm{D^{\left(1\right)}F_{i,s}^{\left(N\right)}-D^{\left(1\right)}F_{i,s}}_{L^2\left(\Omega,H\right)}^2
 =p_i p_i! \norm{f_i^{\left(N\right)}-f_i}^2\longrightarrow0.
\end{equation}
Likewise,
\begin{equation*}
 \sup_{0\leq s\leq1}
 \norm{D^{\left(2\right)}G_{j,s}^{\left(N\right)}-D^{\left(2\right)}G_{j,s}}_{L^2\left(\Omega,H\right)}
 \longrightarrow0.
\end{equation*}
Notice also that the projections are contractions, so
\begin{equation}
\label{eq:uniform-gradient-L2}
 \sup_{N,s}\norm{D^{\left(1\right)}F_{i,s}^{\left(N\right)}}_{L^2\left(\Omega,H\right)}
 \leq\sqrt{p_i p_i!} \norm{f_i},
 \qquad
 \sup_{N,s}\norm{D^{\left(2\right)}G_{j,s}^{\left(N\right)}}_{L^2\left(\Omega,H\right)}
 \leq\sqrt{q_j q_j!} \norm{g_j}.
\end{equation}

These estimates immediately imply convergence of the cross inner
products.  Put
\begin{equation*}
 A_{i,s}^{\left(N\right)}=D^{\left(1\right)}F_{i,s}^{\left(N\right)},\quad A_{i,s}=D^{\left(1\right)}F_{i,s},
 \qquad
 B_{j,s}^{\left(N\right)}=D^{\left(2\right)}G_{j,s}^{\left(N\right)},\quad B_{j,s}=D^{\left(2\right)}G_{j,s}.
\end{equation*}
Then
\begin{equation*}
 Q_{ij,s}^{\left(N\right)}-Q_{ij,s}
 =\left\langle A_{i,s}^{\left(N\right)}-A_{i,s},B_{j,s}^{\left(N\right)}\right\rangle_H
 +\left\langle A_{i,s},B_{j,s}^{\left(N\right)}-B_{j,s}\right\rangle_H,
\end{equation*}
and Cauchy--Schwarz gives
\begin{align*}
 \E\left(\abs{Q_{ij,s}^{\left(N\right)}-Q_{ij,s}}\right)
 &\leq
 \norm{A_{i,s}^{\left(N\right)}-A_{i,s}}_{L^2\left(\Omega,H\right)}
 \norm{B_{j,s}^{\left(N\right)}}_{L^2\left(\Omega,H\right)}\\
 &\quad+
 \norm{A_{i,s}}_{L^2\left(\Omega,H\right)}
 \norm{B_{j,s}^{\left(N\right)}-B_{j,s}}_{L^2\left(\Omega,H\right)}.
\end{align*}
Combining \eqref{eq:gradient-approx-F}--\eqref{eq:uniform-gradient-L2}
shows that
\begin{equation}
\label{eq:Q-uniform-L1}
 \sup_{0\leq s\leq1}
 \E\left(\abs{Q_{ij,s}^{\left(N\right)}-Q_{ij,s}}\right)\longrightarrow0.
\end{equation}
In particular, $Q_{ij,s}\in L^1$ and
\begin{equation*}
 \sup_{N,s}\E\left(\abs{Q_{ij,s}^{\left(N\right)}}\right)
 \leq
 \sqrt{p_i p_i! q_j q_j!} \norm{f_i} \norm{g_j}.
\end{equation*}

We next pass to the expectations
$R_{ij}^{\left(N\right)}\left(s\right)$.  To this end, let us fix some
$s$.
By \eqref{eq:L2-kernel-approx-F} and
\eqref{eq:L2-kernel-approx-G}, every component of the two vectors
converges in $L^2$. Since $d$ and $e$ are finite, it follows that
\begin{equation*}
 \left(\mathbb F_s^{\left(N\right)},\mathbb G_s^{\left(N\right)}\right)
 \longrightarrow\left(\mathbb F_s,\mathbb G_s\right)
\end{equation*}
in $L^2\left(\Omega,\R^{d+e}\right)$, and hence in probability.  Since
$\partial_{x_i y_j}^2h$ is continuous and bounded,
\begin{equation*}
 \Theta_N\left(s\right)=\partial_{x_i y_j}^2h\left(\mathbb F_s^{\left(N\right)},\mathbb G_s^{\left(N\right)}\right)
 \longrightarrow
 \Theta\left(s\right)=\partial_{x_i y_j}^2h\left(\mathbb F_s,\mathbb G_s\right)
\end{equation*}
in probability, with
$\abs{\Theta_N\left(s\right)},\abs{\Theta\left(s\right)}\leq M_{ij}=\norm{\partial_{x_i y_j}^2h}_\infty$.
We claim that
\begin{equation}
\label{eq:R-pointwise-convergence}
 R_{ij}^{\left(N\right)}\left(s\right)=\E\left(\Theta_N\left(s\right)Q_{ij,s}^{\left(N\right)}\right)
 \longrightarrow
 R_{ij}\left(s\right)=\E\left(\Theta\left(s\right)Q_{ij,s}\right).
\end{equation}
Indeed,
\begin{align*}
 \abs{R_{ij}^{\left(N\right)}\left(s\right)-R_{ij}\left(s\right)}
 &\leq M_{ij}\E\left(\abs{Q_{ij,s}^{\left(N\right)}-Q_{ij,s}}\right)+\E\left(\abs{\Theta_N\left(s\right)-\Theta\left(s\right)} \abs{Q_{ij,s}}\right).
\end{align*}
The first term tends to zero by \eqref{eq:Q-uniform-L1}.  For the
second term we use only boundedness and convergence in probability.
Indeed, boundedness implies $\E\left(\abs{\Theta_N\left(s\right)-\Theta\left(s\right)}\right)\to0$.  Moreover, for every
$\Lambda>0$,
\begin{align*}
 \E\left(\abs{\Theta_N\left(s\right)-\Theta\left(s\right)} \abs{Q_{ij,s}}\right)
 &\leq \Lambda\E\left(\abs{\Theta_N\left(s\right)-\Theta\left(s\right)}\right)+2M_{ij}\E\left(\abs{Q_{ij,s}}\mathbf 1_{\left\{\abs{Q_{ij,s}}>\Lambda\right\}}\right).
\end{align*}
First let $N\to\infty$ and then $\Lambda\to\infty$. Since
$Q_{ij,s}\in L^1$, this proves \eqref{eq:R-pointwise-convergence}.

To interchange the limit with the integral in
\eqref{eq:finite-integrated-interpolation}, note that, by Cauchy--Schwarz and
\eqref{eq:uniform-gradient-L2}, for every $N$ and every $s$,
\begin{align*}
 \abs{R_{ij}^{\left(N\right)}\left(s\right)}
 &\leq M_{ij}\E\left(\abs{Q_{ij,s}^{\left(N\right)}}\right)
 \leq M_{ij}
 \norm{D^{\left(1\right)}F_{i,s}^{\left(N\right)}}_{L^2\left(\Omega,H\right)}
 \norm{D^{\left(2\right)}G_{j,s}^{\left(N\right)}}_{L^2\left(\Omega,H\right)}\\
 &\leq
 M_{ij}\sqrt{p_i p_i! q_j q_j!} \norm{f_i} \norm{g_j}.
\end{align*}
The final quantity is a deterministic constant, independent of both
$N$ and $s$, and is therefore integrable on the finite interval
$\left[s_0,s_1\right]$.  The pointwise convergence
\eqref{eq:R-pointwise-convergence} and the dominated convergence
theorem now give
\begin{equation*}
 \lim_{N\to\infty}\int_{s_0}^{s_1} R_{ij}^{\left(N\right)}\left(s\right) ds
 =\int_{s_0}^{s_1} R_{ij}\left(s\right) ds.
\end{equation*}
On the left-hand side of
\eqref{eq:finite-integrated-interpolation}, since $h\in C_b^2$, its gradient is bounded, hence $h$ is
globally Lipschitz.  Therefore the $L^2$ convergences
\eqref{eq:L2-kernel-approx-F}--\eqref{eq:L2-kernel-approx-G} imply
\begin{equation*}
 \E\left(h\left(\mathbb F_t^{\left(N\right)},\mathbb G_t^{\left(N\right)}\right)\right)
 \longrightarrow
 \E\left(h\left(\mathbb F_t,\mathbb G_t\right)\right),
 \qquad t\in\left\{s_0,s_1\right\}.
\end{equation*}
Passing to the limit in \eqref{eq:finite-integrated-interpolation}, we
obtain, for every $0<s_0<s_1<1$,
\begin{equation}
\label{eq:interior-interpolation-identity}
 \E\left(h\left(\mathbb F_{s_1},\mathbb G_{s_1}\right)\right)
 -\E\left(h\left(\mathbb F_{s_0},\mathbb G_{s_0}\right)\right)=\sum_{i=1}^d\sum_{j=1}^e
 \int_{s_0}^{s_1}
 \E\left(
 \partial_{x_i y_j}^2h\left(\mathbb F_s,\mathbb G_s\right)
 Q_{ij,s}\right)ds.
\end{equation}

\medskip
\noindent\emph{Step 3: the endpoints and absolute continuity.}
It remains to let $s_0\downarrow0$ and $s_1\uparrow1$.  Since the
coefficients $\sqrt{s}$ and $\sqrt{1-s}$ in
\eqref{eq:smartpath-noises} are not differentiable at the endpoints, we
argue by continuity in $L^2$.

We make use of a common isonormal process $\mathcal W$ over
$\mathfrak H=H\oplus H\oplus H$, defined by
\begin{equation*}
 \mathcal W\left(u_0,u_1,u_2\right) = W\left(u_0\right)+W'\left(u_1\right)+W''\left(u_2\right).
\end{equation*}
For $s\in\left[0,1\right]$, let $J_{1,s},J_{2,s} \colon H\to\mathfrak H$ be the
isometries
\begin{equation*}
 J_{1,s}u=\left(\sqrt{s} u,\sqrt{1-s} u,0\right),
 \qquad
 J_{2,s}u=\left(\sqrt{s} u,0,\sqrt{1-s} u\right).
\end{equation*}
Then
\begin{equation*}
 W_s^{\left(1\right)}\left(u\right)=\mathcal W\left(J_{1,s}u\right),
 \qquad
 W_s^{\left(2\right)}\left(u\right)=\mathcal W\left(J_{2,s}u\right),
 \qquad u\in H.
\end{equation*}
By Lemma~\ref{lem:isometry-compatibility}, applied with $K=\mathfrak H$,
$Z=\mathcal W$ and $J=J_{1,s}$ or $J=J_{2,s}$, we obtain, for every
$s\in\left[0,1\right]$,
\begin{equation*}
 F_{i,s}=I_{p_i}^{\mathcal W}\left(J_{1,s}^{\otimes p_i}f_i\right),
 \qquad
 G_{j,s}=I_{q_j}^{\mathcal W}\left(J_{2,s}^{\otimes q_j}g_j\right).
\end{equation*}
The maps $s\mapsto J_{a,s}$ are continuous in operator norm on
$\left[0,1\right]$. For example,
\begin{equation*}
 \norm{J_{1,s}-J_{1,t}}_{\mathrm{op}}^2
 =\left(\sqrt{s}-\sqrt{t}\right)^2
 +\left(\sqrt{1-s}-\sqrt{1-t}\right)^2\longrightarrow0
\end{equation*}
as $s \to t$. Since $\norm{J_{a,s}}_{\mathrm{op}}=1$, the telescoping identity for
tensor powers gives
\begin{equation*}
 \norm{J_{a,s}^{\otimes p}-J_{a,t}^{\otimes p}}_{\mathrm{op}}
 \leq p\norm{J_{a,s}-J_{a,t}}_{\mathrm{op}}.
\end{equation*}
The multiple-integral isometry therefore yields
\begin{equation*}
 \E\left(\abs{F_{i,s}-F_{i,t}}^2\right)
 \leq p_i! p_i^2
 \norm{J_{1,s}-J_{1,t}}_{\mathrm{op}}^2\norm{f_i}^2\longrightarrow0,
\end{equation*}
and similarly for $G_{j,s}$.  Hence
$s\mapsto\left(\mathbb F_s,\mathbb G_s\right)$ is continuous in $L^2$ on the
whole interval $\left[0,1\right]$.  Since $h$ is globally Lipschitz, $s\longmapsto\E\left(h\left(\mathbb F_s,\mathbb G_s\right)\right)$
is continuous on $\left[0,1\right]$.

On the right-hand side of
\eqref{eq:interior-interpolation-identity}, the same elementary
Cauchy--Schwarz estimate as above gives, for all $s\in\left[0,1\right]$,
\begin{equation}
\label{eq:endpoint-integrand-bound}
 \abs{\E\left(
 \partial_{x_i y_j}^2h\left(\mathbb F_s,\mathbb G_s\right)Q_{ij,s}
 \right)}
 \leq
 M_{ij}\sqrt{p_i p_i! q_j q_j!} \norm{f_i} \norm{g_j}.
\end{equation}
Thus the integrand is bounded by an $s$-independent integrable
constant.  In particular,
\begin{equation*}
 \int_0^{s_0}\abs{R_{ij}\left(s\right)} ds+\int_{s_1}^1\abs{R_{ij}\left(s\right)} ds
 \longrightarrow0
 \qquad\left(s_0\downarrow0,\ s_1\uparrow1\right).
\end{equation*}
Passing to the endpoints in
\eqref{eq:interior-interpolation-identity} proves
\eqref{eq:interpolation-identity}.  More generally, the same argument
shows that for every $0\leq t_0<t_1\leq1$,
\begin{equation*}
 \Phi_h\left(t_1\right)-\Phi_h\left(t_0\right)
 =\sum_{i,j}\int_{t_0}^{t_1} R_{ij}\left(s\right) ds.
\end{equation*}
By \eqref{eq:R-pointwise-convergence}, each $R_{ij}$ is the pointwise
limit of the measurable functions $R_{ij}^{\left(N\right)}$ and is therefore
measurable.  Together with the uniform bound
\eqref{eq:endpoint-integrand-bound}, the right-hand side is thus the
integral of a bounded measurable function of $s$.  Hence $\Phi_h$ is
absolutely continuous on $\left[0,1\right]$.  This completes the proof.
\end{proof}
\subsection{A uniform cross-Malliavin estimate}\label{sec:cross}

The next lemma is the key quantitative estimate. It is entirely
algebraic and follows from the product formula \eqref{prod}.

\begin{lemma}
\label{lem:cross-malliavin}
Let $p,q\geq1$, $f\in H^{\odot p}$ and $g\in H^{\odot q}$. Let
\begin{equation*}
 F_s=I_p^{W_s^{\left(1\right)}}\left(f\right),\qquad
 G_s=I_q^{W_s^{\left(2\right)}}\left(g\right).
\end{equation*}
Then, for every $s\in\left[0,1\right]$,
\begin{equation}
\label{eq:cross-malliavin-bound}
 \norm{\left\langle D^{\left(1\right)}F_s,D^{\left(2\right)}G_s\right\rangle_H}_{L^2\left(\Omega\right)}
 \leq \mathcal A_{p,q}\left(f,g\right),
\end{equation}
where $\mathcal A_{p,q}$ is defined in \eqref{eq:Adef}. In particular,
with the constant $c_{p,q}^+$ of \eqref{eq:kappa},
which depends only on $p$ and $q$,
\begin{equation}
\label{eq:cross-malliavin-simple}
 \sup_{0\leq s\leq1}
 \norm{\left\langle D^{\left(1\right)}F_s,D^{\left(2\right)}G_s\right\rangle_H}_{L^2\left(\Omega\right)}
 \leq c_{p,q}^+
 \left(\sum_{\ell=1}^{p\wedge q}\norm{f\otimes_\ell g}_{H^{\otimes\left(p+q-2\ell\right)}}^2\right)^{1/2}.
\end{equation}
\end{lemma}

\begin{proof}
We first work with finite-rank kernels in order to make every basis
expansion finite.  We then pass to general kernels by continuity.

\medskip
\noindent\emph{Step 1: a common Gaussian realization for a fixed $s$.}
Fix $s\in\left[0,1\right]$ and set $K=H\oplus H$.  Let $Z$ be an isonormal
Gaussian process over $K$.  Define $U,V_s \colon H\to K$ by
\begin{equation*}
 U\left(u\right)=\left(u,0\right),
 \qquad
 V_s\left(u\right)=\left(su,\sqrt{1-s^2} u\right),
 \qquad u\in H.
\end{equation*}
Both maps are isometries and
\begin{equation}
\label{eq:UV-cross-product}
 \left\langle U\left(u\right),V_s\left(v\right)\right\rangle_K=s\left\langle u,v\right\rangle_H,
 \qquad u,v\in H.
\end{equation}
Therefore the pair of isonormal processes
\begin{equation*}
 u\longmapsto Z\left(Uu\right),
 \qquad
 u\longmapsto Z\left(V_su\right)
\end{equation*}
has the same joint law as $\left(W_s^{\left(1\right)},W_s^{\left(2\right)}\right)$.  By
Lemma~\ref{lem:isometry-compatibility}, applied with $J=U$ and with
$J=V_s$, we may consequently work with the realization
\begin{equation*}
 F_s=I_p^Z\left(U^{\otimes p}f\right),
 \qquad
 G_s=I_q^Z\left(V_s^{\otimes q}g\right).
\end{equation*}

We stress that the intrinsic gradients $D^{\left(1\right)}$ and
$D^{\left(2\right)}$ must not be confused with the Malliavin gradient
$D^Z$ on the isonormal space $\left(Z,K\right)$. By
\eqref{eq:derivative-multiple-integral} and
\eqref{eq:functoriality-multiple-integrals},
\begin{equation*}
 D^ZF_s=U\left(D^{\left(1\right)}F_s\right),
 \qquad
 D^ZG_s=V_s\left(D^{\left(2\right)}G_s\right);
\end{equation*}
indeed, testing the first identity against $Uu$, $u\in H$, gives
$pI_{p-1}^Z\left(U^{\otimes\left(p-1\right)}\left(f\otimes_1u\right)\right)$ on both
sides, while both sides take values in the closed subspace
$U\left(H\right)$ of $K$. The second identity is proved in the same way.
Consequently, by \eqref{eq:UV-cross-product},
\begin{equation*}
 \left\langle D^ZF_s,D^ZG_s\right\rangle_K
 =s\left\langle D^{\left(1\right)}F_s,D^{\left(2\right)}G_s\right\rangle_H.
\end{equation*}
Our aim is to estimate the intrinsic inner product on the right, not
the common-space inner product on the left.

\medskip
\noindent\emph{Step 2: coordinate representation of the intrinsic gradients.}
Assume for the moment that $f$ and $g$ are supported by the same
finite-dimensional subspace $E\subset H$.  Choose an orthonormal basis
$\left(e_a\right)_{a\geq1}$ of $H$ whose first finitely many vectors span $E$, and
set $m=p-1$, $n=q-1$, and
\begin{equation*}
 f_a=f\otimes_1e_a\in H^{\odot m},
 \qquad
 g_a=g\otimes_1e_a\in H^{\odot n}.
\end{equation*}
Only finitely many $f_a$ and $g_a$ are nonzero.  By the derivative
formula for multiple integrals, the intrinsic gradients are
\begin{equation}
\label{eq:intrinsic-gradient-coordinate-crosslemma}
 D^{\left(1\right)}F_s
 =p\sum_a I_m^Z\left(U^{\otimes m}f_a\right)e_a,
 \qquad
 D^{\left(2\right)}G_s
 =q\sum_a I_n^Z\left(V_s^{\otimes n}g_a\right)e_a.
\end{equation}
Indeed, taking the scalar product of the first identity with an
arbitrary $u\in H$ gives
$pI_m^Z\left(U^{\otimes m}\left(f\otimes_1u\right)\right)$, which is precisely the defining
formula for the Malliavin derivative. The second identity is analogous.
Taking the $H$-inner product in
\eqref{eq:intrinsic-gradient-coordinate-crosslemma} gives
\begin{equation}
\label{eq:Q-start}
 Q_s=\left\langle D^{\left(1\right)}F_s,D^{\left(2\right)}G_s\right\rangle_H
 =pq\sum_a I_m^Z\left(U^{\otimes m}f_a\right)
 I_n^Z\left(V_s^{\otimes n}g_a\right).
\end{equation}

\medskip
\noindent\emph{Step 3: product formula and appearance of the contractions.}
Apply the product formula \eqref{prod} to each product in
\eqref{eq:Q-start}.  We obtain
\begin{equation}
\label{eq:Q-product}
\begin{split}
 Q_s=pq\sum_{r=0}^{m\wedge n}
 r!\binom mr\binom nr
 \sum_a I_{m+n-2r}^Z\left(
 \left(U^{\otimes m}f_a\right)\otimes_r\left(V_s^{\otimes n}g_a\right)
 \right).
\end{split}
\end{equation}
We now identify the kernel inside the multiple integral by means of
two tensor identities.

\medskip
\noindent\emph{Claim.}
For every $0\leq r\leq m\wedge n$ and every index $a$,
\begin{equation}
\label{eq:Uv-contraction}
 \left(U^{\otimes m}f_a\right)\otimes_r\left(V_s^{\otimes n}g_a\right)
 =s^r \mathcal U_{r,s}\left(f_a\otimes_rg_a\right),
\end{equation}
where
\begin{equation*}
 \mathcal U_{r,s}
 =U^{\otimes\left(m-r\right)}\otimes V_s^{\otimes\left(n-r\right)}.
\end{equation*}
Moreover,
\begin{equation}
\label{eq:extra-contraction}
 \sum_a f_a\otimes_rg_a=f\otimes_{r+1}g.
\end{equation}
Here the free tensor coordinates are kept in the natural order: the
uncontracted coordinates coming from $f$ precede those coming from
$g$.  Since $f$ and $g$ are symmetric, the particular choice of the
$r+1$ contracted slots is immaterial.

\smallskip
\noindent\emph{Proof of the claim.}
We first prove \eqref{eq:Uv-contraction}.  By bilinearity of the
contraction map, it is enough to check the identity on elementary
tensors.  Let
\begin{equation*}
 x=x_1\otimes\cdots\otimes x_m,\qquad
 y=y_1\otimes\cdots\otimes y_n.
\end{equation*}
With the convention that the first $r$ coordinates are contracted,
\begin{equation*}
 x\otimes_r y
 =\left(\prod_{b=1}^r\left\langle x_b,y_b\right\rangle_H\right)
 x_{r+1}\otimes\cdots\otimes x_m
 \otimes y_{r+1}\otimes\cdots\otimes y_n.
\end{equation*}
Therefore, using \eqref{eq:UV-cross-product},
\begin{align*}
 \left(U^{\otimes m}x\right)\otimes_r\left(V_s^{\otimes n}y\right)
 &=
 \left(\prod_{b=1}^r\left\langle Ux_b,V_sy_b\right\rangle_K\right)
 Ux_{r+1}\otimes\cdots\otimes Ux_m
 \otimes V_sy_{r+1}\otimes\cdots\otimes V_sy_n\\
 &=s^r
 \left(\prod_{b=1}^r\left\langle x_b,y_b\right\rangle_H\right)
 Ux_{r+1}\otimes\cdots\otimes Ux_m
 \otimes V_sy_{r+1}\otimes\cdots\otimes V_sy_n\\
 &=s^r \mathcal U_{r,s}\left(x\otimes_r y\right).
\end{align*}
The identity extends by linearity to finite linear combinations of
elementary tensors, and hence applies to the finite-rank tensors
$f_a$ and $g_a$.  This proves \eqref{eq:Uv-contraction}.

We next prove \eqref{eq:extra-contraction}.  Let
$e_1,\ldots,e_M$ be an orthonormal basis of the finite-dimensional
space $E$ supporting $f$ and $g$, and write
\begin{equation*}
 f_{i_1,\ldots,i_p}
 =\left\langle f,e_{i_1}\otimes\cdots\otimes e_{i_p}\right\rangle,
 \qquad
 g_{j_1,\ldots,j_q}
 =\left\langle g,e_{j_1}\otimes\cdots\otimes e_{j_q}\right\rangle.
\end{equation*}
Because $f$ and $g$ are symmetric, we may place the coordinate being
contracted with $e_a$ first.  Thus, if
$\mathbf i=\left(i_1,\ldots,i_{m-r}\right)$ and
$\mathbf j=\left(j_1,\ldots,j_{n-r}\right)$, the coefficient of
$f_a\otimes_rg_a$ in front of
\begin{equation*}
 e_{i_1}\otimes\cdots\otimes e_{i_{m-r}}
 \otimes e_{j_1}\otimes\cdots\otimes e_{j_{n-r}}
\end{equation*}
is
\begin{equation*}
 \sum_{b_1,\ldots,b_r=1}^M
 f_{a,b_1,\ldots,b_r,\mathbf i} 
 g_{a,b_1,\ldots,b_r,\mathbf j}.
\end{equation*}
After summing over $a$, this coefficient becomes
\begin{equation*}
 \sum_{a,b_1,\ldots,b_r=1}^M
 f_{a,b_1,\ldots,b_r,\mathbf i} 
 g_{a,b_1,\ldots,b_r,\mathbf j},
\end{equation*}
which is exactly the coefficient of $f\otimes_{r+1}g$ in the same
free tensor coordinates.  Hence
\eqref{eq:extra-contraction} holds coefficient by coefficient.  This
proves the claim.

\medskip
Substituting \eqref{eq:Uv-contraction} and
\eqref{eq:extra-contraction} into \eqref{eq:Q-product} yields
\begin{equation}
\label{eq:Q-chaos-expansion}
 Q_s=pq\sum_{r=0}^{m\wedge n}
 r!\binom mr\binom nr s^r
 I_{m+n-2r}^Z\left(
 \mathcal U_{r,s}\left(f\otimes_{r+1}g\right)
 \right).
\end{equation}
As usual, the multiple integral automatically replaces the displayed
kernel by its symmetrization.  Notice that the term indexed by $r$
involves precisely the contraction of order $r+1$. Thus all and only
the contractions $f\otimes_\ell g$, $1\leq\ell\leq p\wedge q$, appear.

\medskip
\noindent\emph{Step 4: the $L^2$ estimate.}
For distinct values of $r$, the chaos orders
\begin{equation*}
 m+n-2r=p+q-2-2r
\end{equation*}
are distinct.  Hence the summands in
\eqref{eq:Q-chaos-expansion} are pairwise orthogonal in $L^2\left(\Omega\right)$.
The isometry of multiple integrals therefore gives the exact identity
\begin{equation}
\label{eq:Q-L2-exact}
 \E\left(Q_s^2\right)
 =p^2q^2\sum_{r=0}^{m\wedge n}
 \left(r!\right)^2\binom mr^2\binom nr^2s^{2r}\left(m+n-2r\right)!
 \norm{\widetilde{\mathcal U_{r,s}\left(f\otimes_{r+1}g\right)}}^2.
\end{equation}
We now bound the kernel norm.  Recall that symmetrization satisfies
$\norm{\widetilde w}\leq\norm{w}$. Although the ranges of $U$ and $V_s$
are not orthogonal, the first $m-r$ tensor coordinates and the last
$n-r$ tensor coordinates are distinct, so that the map
\begin{equation*}
 U^{\otimes\left(m-r\right)}\otimes V_s^{\otimes\left(n-r\right)}
 \colon H^{\otimes\left(m-r\right)}\otimes H^{\otimes\left(n-r\right)}
 \longrightarrow
 K^{\otimes\left(m+n-2r\right)}
\end{equation*}
is the tensor product of two isometries, and is therefore itself an
isometry.  Consequently,
\begin{equation}
\label{eq:Urs-isometry}
 \norm{\widetilde{\mathcal U_{r,s}\left(f\otimes_{r+1}g\right)}}
 \leq\norm{f\otimes_{r+1}g}.
\end{equation}
Since $0\leq s\leq1$, combining
\eqref{eq:Q-L2-exact} and \eqref{eq:Urs-isometry} gives
\begin{equation*}
 \E\left(Q_s^2\right)
 \leq p^2q^2\sum_{r=0}^{m\wedge n}
 \left(r!\right)^2\binom mr^2\binom nr^2\left(m+n-2r\right)!
 \norm{f\otimes_{r+1}g}^2
 =\mathcal A_{p,q}\left(f,g\right)^2.
\end{equation*}
This proves \eqref{eq:cross-malliavin-bound} for finite-rank kernels.
The simplified estimate \eqref{eq:cross-malliavin-simple} follows
immediately from the upper bound in
\eqref{eq:A-two-sided-equivalence}.

\medskip
\noindent\emph{Step 5: passage to general kernels.}
Let $P_N$ be orthogonal projections onto an increasing sequence of
finite-dimensional subspaces whose union is dense in $H$, and set
\begin{equation*}
 f^{\left(N\right)}=P_N^{\otimes p}f,
 \qquad
 g^{\left(N\right)}=P_N^{\otimes q}g.
\end{equation*}
Then $f^{\left(N\right)}\to f$ and $g^{\left(N\right)}\to g$ in their Hilbert tensor norms.
For every $\ell\leq p\wedge q$, the contraction map is continuous and
satisfies $\norm{u\otimes_\ell v}\leq\norm{u} \norm{v}$. Therefore
\begin{align*}
 \norm{f^{\left(N\right)}\otimes_\ell g^{\left(N\right)}-f\otimes_\ell g}
 \leq
 \norm{f^{\left(N\right)}-f} \norm{g^{\left(N\right)}}
 +\norm{f} \norm{g^{\left(N\right)}-g}\longrightarrow0.
\end{align*}
Fix $s$.  Let $S_s^{\left(N\right)}$ denote the right-hand side of
\eqref{eq:Q-chaos-expansion} with $f^{\left(N\right)},g^{\left(N\right)}$ in place of $f,g$,
and let $S_s$ be the same finite sum with the limiting kernels.  By the
preceding contraction convergence, the isometry of $\mathcal U_{r,s}$,
and the multiple-integral isometry, every chaos term in
$S_s^{\left(N\right)}$ converges in $L^2$ to the corresponding term in $S_s$.
Since the number of terms is finite,
\begin{equation}
\label{eq:S-N-L2-limit}
 S_s^{\left(N\right)}\longrightarrow S_s
 \qquad\text{in }L^2\left(\Omega\right).
\end{equation}
For finite-rank kernels we already proved
$S_s^{\left(N\right)}=Q_s^{\left(N\right)}$, where
\begin{equation*}
 Q_s^{\left(N\right)}
 =\left\langle D^{\left(1\right)}I_p^{W_s^{\left(1\right)}}\left(f^{\left(N\right)}\right),
 D^{\left(2\right)}I_q^{W_s^{\left(2\right)}}\left(g^{\left(N\right)}\right)\right\rangle_H.
\end{equation*}
On the other hand, the derivative isometry
\eqref{eq:gradient-isometry-chaos} and the same Cauchy--Schwarz
argument used in the proof of Lemma~\ref{lem:interpolation-identity}
show that
\begin{equation*}
 Q_s^{\left(N\right)}\longrightarrow
 Q_s=\left\langle D^{\left(1\right)}F_s,D^{\left(2\right)}G_s\right\rangle_H
 \qquad\text{in }L^1\left(\Omega\right).
\end{equation*}
But \eqref{eq:S-N-L2-limit} also implies $S_s^{\left(N\right)}\to S_s$ in
$L^1$.  Uniqueness of the $L^1$ limit therefore gives $Q_s=S_s$
almost surely.  Thus the chaos expansion
\eqref{eq:Q-chaos-expansion} remains valid for arbitrary kernels.
Applying the orthogonality and isometry argument of Step~4 directly to
this expansion proves \eqref{eq:cross-malliavin-bound} for general
$f$ and $g$, with the same constant, uniformly for $s\in\left[0,1\right]$.
This completes the proof.
\end{proof}

\subsection{Test functions with bounded Hessian}\label{sec:bounded-hessian}

Lemma~\ref{lem:interpolation-identity} holds for bounded $C^2$ test
functions. The Wasserstein bounds require test functions with bounded
Hessian which, after removing an affine part, may grow quadratically.
We now verify that the interpolation identity remains valid for this
larger class.

\begin{lemma}
\label{lem:interpolation-bounded-hessian}
Let $h\in C^2\left(\R^{d+e}\right)$ and assume
\begin{equation}
\label{eq:bounded-hessian-assump}
 M_h=\sup_{z\in\R^{d+e}}
 \norm{\nabla^2h\left(z\right)}_{\mathrm{op}}<\infty.
\end{equation}
Then $h\left(\mathbb F_s,\mathbb G_s\right)$ is integrable for every
$s\in\left[0,1\right]$, and
\begin{equation}
\label{eq:interpolation-bounded-hessian}
\begin{split}
 &\E\left(h\left(\mathbb F,\mathbb G\right)\right)
 -\int h d\left(\mathcal L\left(\mathbb F\right)
                  \otimes\mathcal L\left(\mathbb G\right)\right)\\
 &\qquad=
 \int_0^1\sum_{i=1}^d\sum_{j=1}^e
 \E\left(
 \partial_{x_i y_j}^2h\left(\mathbb F_s,\mathbb G_s\right)
 \left\langle D^{\left(1\right)}F_{i,s},D^{\left(2\right)}G_{j,s}\right\rangle_H
 \right)ds.
\end{split}
\end{equation}
In particular, with $\mu=\mathcal L\left(\mathbb F,\mathbb G\right)$ and
$\nu=\mathcal L\left(\mathbb F\right)\otimes\mathcal L\left(\mathbb G\right)$,
\begin{equation}
\label{eq:bounded-hessian-test-bound}
 \abs{
 \int h d\mu-\int h d\nu
 }
 \leq
 M_h \norm{\mathbf A\left(\mathbf f,\mathbf g\right)}_{\ell^1},
\end{equation}
and, more sharply in matrix form,
\begin{equation}
\label{eq:bounded-hessian-matrix-bound}
 \abs{
 \int h d\mu-\int h d\nu
 }
 \leq
 M_h \sqrt{d\wedge e} \norm{\mathbf A\left(\mathbf f,\mathbf g\right)}_{\mathrm{HS}}.
\end{equation}
\end{lemma}

\begin{proof}
We first record the growth implied by
\eqref{eq:bounded-hessian-assump}. Taylor's formula along the segment
$t\mapsto tz$ gives, for every $z\in\R^{d+e}$,
\begin{align}
 \abs{\nabla h\left(z\right)}
 &\leq \abs{\nabla h\left(0\right)}+M_h\abs{z},
 \label{eq:grad-growth-hessian}
\end{align}
and
\begin{align}
 \abs{h\left(z\right)}
 \leq \abs{h\left(0\right)}+\abs{\nabla h\left(0\right)} \abs{z}+\frac{M_h}{2}\abs{z}^2.
 \label{eq:quad-growth-hessian}
\end{align}
Since each component of $\left(\mathbb F_s,\mathbb G_s\right)$ has a finite second
moment, uniformly in $s$, \eqref{eq:quad-growth-hessian} shows that all
expectations in the left-hand side of
\eqref{eq:interpolation-bounded-hessian} are finite.

Choose $\chi\in C_c^\infty\left(\R^{d+e}\right)$ such that
$0\leq\chi\leq1$, $\chi\left(z\right)=1$ for $\abs{z}\leq1$ and $\chi\left(z\right)=0$
for $\abs{z}\geq2$, and set, for every integer $k\geq1$,
\begin{equation*}
 \chi_k\left(z\right)=\chi\left(z/k\right),\qquad h_k\left(z\right)=h\left(z\right)\chi_k\left(z\right).
\end{equation*}
Then $h_k\in C_c^2\left(\R^{d+e}\right)\subset C_b^2\left(\R^{d+e}\right)$,
so Lemma~\ref{lem:interpolation-identity} gives
\begin{equation}
\label{eq:interp-cutoff-Z2}
 \E\left(h_k\left(\mathbb F,\mathbb G\right)\right)
 -\E\left(h_k\left(\mathbb F_0,\mathbb G_0\right)\right)=
 \int_0^1\sum_{i,j}
 \E\left(
 \partial_{x_i y_j}^2h_k\left(\mathbb F_s,\mathbb G_s\right)
 Q_{ij,s}
 \right)ds,
\end{equation}
where, for brevity,
\begin{equation*}
 Q_{ij,s}=
 \left\langle D^{\left(1\right)}F_{i,s},D^{\left(2\right)}G_{j,s}\right\rangle_H.
\end{equation*}
By Lemma~\ref{lem:cross-malliavin},
\begin{equation}
\label{eq:Q-L1-A-Z2}
 \sup_{0\leq s\leq1}\E\left(\abs{Q_{ij,s}}\right)
 \leq
 \sup_{0\leq s\leq1}\norm{Q_{ij,s}}_{L^2\left(\Omega\right)}
 \leq \mathcal A_{p_i,q_j}\left(f_i,g_j\right).
\end{equation}

We now justify passage to the limit $k\to\infty$ in
\eqref{eq:interp-cutoff-Z2}. The endpoint terms converge by dominated
convergence. Indeed, $h_k\left(z\right)\to h\left(z\right)$ pointwise and
$\abs{h_k\left(z\right)}\leq\abs{h\left(z\right)}$, while \eqref{eq:quad-growth-hessian} is integrable
under the laws of $\left(\mathbb F,\mathbb G\right)$ and
$\left(\mathbb F_0,\mathbb G_0\right)$.

For the right-hand side, the product rule gives
\begin{equation}
\label{eq:hessian-cutoff-Z2}
\begin{split}
 \partial_{ab}^2 h_k
 &=\chi_k\partial_{ab}^2h
   +\left(\partial_a h\right)\left(\partial_b\chi_k\right)
   +\left(\partial_b h\right)\left(\partial_a\chi_k\right)
   +h \partial_{ab}^2\chi_k,
\end{split}
\end{equation}
for any coordinate indices $a,b$. There exists a constant $C_\chi$
such that
\begin{equation*}
 \norm{\nabla\chi_k}_\infty\leq \frac{C_\chi}{k},
 \qquad
 \sup_z\norm{\nabla^2\chi_k\left(z\right)}_{\mathrm{op}}
 \leq \frac{C_\chi}{k^2}.
\end{equation*}
The derivatives of $\chi_k$ are supported in
$\left\{k\leq\abs{z}\leq2k\right\}$. Hence, on this annulus,
\eqref{eq:grad-growth-hessian}--\eqref{eq:quad-growth-hessian} imply
\begin{align*}
 \frac{\abs{\nabla h\left(z\right)}}{k}
 \leq \abs{\nabla h\left(0\right)}+2M_h\quad\text{and}\quad
 \frac{\abs{h\left(z\right)}}{k^2}
 \leq \abs{h\left(0\right)}+2\abs{\nabla h\left(0\right)}+2M_h,
\end{align*}
where we used $k\geq1$. It follows from
\eqref{eq:hessian-cutoff-Z2} that there exists a finite constant
$C_h$, depending on $h$ and on the fixed cutoff $\chi$ but not on $k$,
such that
\begin{equation}
\label{eq:uniform-cutoff-hessian}
 \sup_{k\geq1}\sup_{z\in\R^{d+e}}
 \norm{\nabla^2h_k\left(z\right)}_{\mathrm{op}}
 \leq C_h.
\end{equation}
For each fixed $z$, one has $h_k=h$ in a neighborhood of $z$ once
$k>\abs{z}$. Therefore
\begin{equation}
\label{eq:hessian-cutoff-pointwise}
 \partial_{x_i y_j}^2h_k\left(z\right)
 \longrightarrow
 \partial_{x_i y_j}^2h\left(z\right).
\end{equation}
We now pass to the limit on the right-hand side. Fix $i,j$ and $s\in\left[0,1\right]$, and define
\begin{equation*}
 R_{ij}^{\left(k\right)}\left(s\right)
 =\E\left(
 \partial_{x_i y_j}^2h_k\left(\mathbb F_s,\mathbb G_s\right)Q_{ij,s}
 \right),
 \qquad
 R_{ij}\left(s\right)
 =\E\left(
 \partial_{x_i y_j}^2h\left(\mathbb F_s,\mathbb G_s\right)Q_{ij,s}
 \right).
\end{equation*}
For this fixed $s$, \eqref{eq:hessian-cutoff-pointwise} implies
almost sure convergence of the first factor, whereas
\eqref{eq:uniform-cutoff-hessian} gives
\begin{equation*}
 \abs{
 \partial_{x_i y_j}^2h_k\left(\mathbb F_s,\mathbb G_s\right)Q_{ij,s}
 }
 \leq C_h\abs{Q_{ij,s}}.
\end{equation*}
Since $Q_{ij,s}\in L^1$ by \eqref{eq:Q-L1-A-Z2}, dominated
convergence in $\omega$ yields, as $k\to\infty$,
\begin{equation}
\label{eq:R-cutoff-pointwise-s}
 R_{ij}^{\left(k\right)}\left(s\right)\longrightarrow R_{ij}\left(s\right)
\end{equation}
for every fixed $s$. For each $k$, the function
$s\mapsto R_{ij}^{\left(k\right)}\left(s\right)$ is measurable: this is exactly the
measurability established in the proof of
Lemma~\ref{lem:interpolation-identity}, applied to the bounded
$C^2$ function $h_k$. Hence \eqref{eq:R-cutoff-pointwise-s} also
shows that $s\mapsto R_{ij}\left(s\right)$ is measurable as a pointwise limit.
Moreover, using again \eqref{eq:uniform-cutoff-hessian} and
\eqref{eq:Q-L1-A-Z2},
\begin{equation*}
 \abs{R_{ij}^{\left(k\right)}\left(s\right)}
 \leq C_h\E\left(\abs{Q_{ij,s}}\right)
 \leq C_h\mathcal A_{p_i,q_j}\left(f_i,g_j\right),
 \qquad s\in\left[0,1\right],
\end{equation*}
where the final bound is deterministic and independent of both $k$
and $s$. Dominated convergence on the interval $\left[0,1\right]$,
as $k\to\infty$, now gives
\begin{equation*}
 \int_0^1 R_{ij}^{\left(k\right)}\left(s\right) ds
 \longrightarrow
 \int_0^1 R_{ij}\left(s\right) ds.
\end{equation*}
Since the sum over $i,j$ is finite, we may pass to the limit in each
term of \eqref{eq:interp-cutoff-Z2}. This proves
\eqref{eq:interpolation-bounded-hessian}.

For the coordinatewise estimate, note that
\begin{equation*}
 \abs{\partial_{x_i y_j}^2h\left(z\right)}
 \leq \norm{\nabla^2h\left(z\right)}_{\mathrm{op}}
 \leq M_h.
\end{equation*}
Taking absolute values in \eqref{eq:interpolation-bounded-hessian},
using \eqref{eq:Q-L1-A-Z2}, and summing over $i,j$ yields
\eqref{eq:bounded-hessian-test-bound}.

We finally prove the matrix refinement
\eqref{eq:bounded-hessian-matrix-bound}. For
$z=\left(x,y\right)\in\R^d\times\R^e$, let
\begin{equation*}
 B_h\left(z\right)=\left(\partial_{x_i y_j}^2h\left(z\right)\right)_{1\leq i\leq d,
 1\leq j\leq e}
 \in\R^{d\times e}
\end{equation*}
be the mixed block of the Hessian, and for $s\in\left[0,1\right]$ let
\begin{equation*}
 \mathbf Q_s=\left(Q_{ij,s}\right)_{1\leq i\leq d,
 1\leq j\leq e}
 \in\R^{d\times e}.
\end{equation*}
If $P_x \colon \R^{d+e}\to\R^d$ denotes the orthogonal
projection onto the first block and
$\iota_y \colon \R^e\to\R^{d+e}$ the canonical isometric
embedding into the second block, then
\begin{equation*}
 B_h\left(z\right)=P_x\nabla^2h\left(z\right)\iota_y.
\end{equation*}
Therefore
\begin{equation*}
 \norm{B_h\left(z\right)}_{\mathrm{op}}
 \leq \norm{\nabla^2h\left(z\right)}_{\mathrm{op}}
 \leq M_h.
\end{equation*}
With the notation of Subsection~\ref{sec:notation}, the integrand in \eqref{eq:interpolation-bounded-hessian} satisfies
pointwise
\begin{equation*}
 \abs{
 \sum_{i,j}\partial_{x_i y_j}^2h\left(\mathbb F_s,\mathbb G_s\right)
 Q_{ij,s}
 }
 =\abs{\left\langle B_h\left(\mathbb F_s,\mathbb G_s\right),\mathbf Q_s\right\rangle_{\mathrm{HS}}}
 \leq M_h \norm{\mathbf Q_s}_*.
\end{equation*}
For every $d\times e$ matrix $A$,
\begin{equation*}
 \norm{A}_*\leq\sqrt{\operatorname{rank}\left(A\right)} \norm{A}_{\mathrm{HS}}
 \leq\sqrt{d\wedge e} \norm{A}_{\mathrm{HS}}.
\end{equation*}
Consequently, by Cauchy--Schwarz and Lemma~\ref{lem:cross-malliavin},
\begin{align*}
 \E\left(\norm{\mathbf Q_s}_*\right)
 &\leq \sqrt{d\wedge e} \E\left(\norm{\mathbf Q_s}_{\mathrm{HS}}\right)
 \leq \sqrt{d\wedge e}
 \left(\E\left(\norm{\mathbf Q_s}_{\mathrm{HS}}^2\right)\right)^{1/2}\\
 &=\sqrt{d\wedge e}
 \left(\sum_{i=1}^d\sum_{j=1}^e\E\left(\abs{Q_{ij,s}}^2\right)\right)^{1/2}\\
 &\leq \sqrt{d\wedge e}
 \left(\sum_{i=1}^d\sum_{j=1}^e
 \mathcal A_{p_i,q_j}\left(f_i,g_j\right)^2\right)^{1/2}
 =\sqrt{d\wedge e} \norm{\mathbf A\left(\mathbf f,\mathbf g\right)}_{\mathrm{HS}},
\end{align*}
uniformly in $s$. Integrating in $s$ in
\eqref{eq:interpolation-bounded-hessian} proves
\eqref{eq:bounded-hessian-matrix-bound}.
\end{proof}

\section{Proofs of the main results}\label{sec:proofs}

\subsection{The smooth Wasserstein bounds}

\begin{proof}[Proof of Theorem~\ref{thm:main-new}]
Let $h\in C_b^2\left(\R^{d+e}\right)$. By
Lemma~\ref{lem:interpolation-identity},
\begin{align*}
 &\abs{\E\left(h\left(\mathbb F,\mathbb G\right)\right)
 -\int h d\left(\mathcal L\left(\mathbb F\right)\otimes\mathcal L\left(\mathbb G\right)\right)}\\
 &\quad\leq
 \sum_{i=1}^d\sum_{j=1}^e
 \int_0^1
 \norm{\partial_{x_i y_j}^2h}_\infty
 \E\left(\abs{\left\langle D^{\left(1\right)}F_{i,s},D^{\left(2\right)}G_{j,s}\right\rangle_H}\right)ds.
\end{align*}
By Cauchy--Schwarz and Lemma~\ref{lem:cross-malliavin},
\begin{equation*}
 \E\left(\abs{\left\langle D^{\left(1\right)}F_{i,s},D^{\left(2\right)}G_{j,s}\right\rangle_H}\right)
 \leq \mathcal A_{p_i,q_j}\left(f_i,g_j\right)
\end{equation*}
uniformly in $s$. Hence
\begin{equation*}
 \abs{\E\left(h\left(\mathbb F,\mathbb G\right)\right)
 -\int h d\left(\mathcal L\left(\mathbb F\right)\otimes\mathcal L\left(\mathbb G\right)\right)}
 \leq \norm{h}_2
 \sum_{i=1}^d\sum_{j=1}^e
 \mathcal A_{p_i,q_j}\left(f_i,g_j\right).
\end{equation*}
Taking the supremum over $\norm{h}_2\leq1$ proves
\eqref{eq:main-A}. The estimate \eqref{eq:main-D} follows from the
upper bound in \eqref{eq:A-two-sided-equivalence}, applied to each
pair $\left(f_i,g_j\right)$. Combining \eqref{eq:main-D} with
\eqref{eq:D-vs-totalDelta} proves \eqref{eq:main-Delta}.

If $f_i\otimes_1g_j=0$ for every $i,j$, Corollary~\ref{cor:UZ-vector}
implies that $\mathbb F$ and $\mathbb G$ are independent, so the distance
vanishes. Conversely, if the distance vanishes, the two laws coincide,
thus the two vectors are independent, and Corollary~\ref{cor:UZ-vector}
gives $f_i\otimes_1g_j=0$ for all $i,j$.
\end{proof}

\begin{proof}[Proof of Theorem~\ref{cor:single-pair}]
Take $d=e=1$ in Theorem~\ref{thm:main-new}. Then \eqref{eq:main-A} is the
first inequality in \eqref{eq:single-pair}, and the second one follows
from \eqref{eq:A-two-sided-equivalence} and \eqref{eq:D-vs-Delta}.
\end{proof}

\subsection{The covariance inequality}

\begin{proof}[Proof of Corollary~\ref{cor:covariance}]
Assume first that $\varphi\in C_b^2\left(\R^d\right)$ and
$\psi\in C_b^2\left(\R^e\right)$. Then
$h\left(x,y\right)=\varphi\left(x\right)\psi\left(y\right)$ belongs to
$C_b^2\left(\R^{d+e}\right)$ and
$\partial_{x_i y_j}^2h\left(x,y\right)=\partial_i\varphi\left(x\right)\partial_j\psi\left(y\right)$.
Since $\left(\mathbb F_0,\mathbb G_0\right)$ has law
$\mathcal L\left(\mathbb F\right)\otimes\mathcal L\left(\mathbb G\right)$
by \eqref{eq:endpoint-laws}, we have
$\E\left(h\left(\mathbb F,\mathbb G\right)\right)-\E\left(h\left(\mathbb F_0,\mathbb G_0\right)\right)
=\Cov\left(\varphi\left(\mathbb F\right),\psi\left(\mathbb G\right)\right)$.
With
$\mathbf Q_s=\left(\left\langle D^{\left(1\right)}F_{i,s},D^{\left(2\right)}G_{j,s}\right\rangle_H\right)_{1\leq i\leq d,\ 1\leq j\leq e}$,
Lemma~\ref{lem:interpolation-identity} therefore gives
\begin{equation*}
\Cov\left(\varphi\left(\mathbb F\right),\psi\left(\mathbb G\right)\right)
=\int_0^1\E\left(\left\langle\nabla\varphi\left(\mathbb F_s\right),
\mathbf Q_s\nabla\psi\left(\mathbb G_s\right)\right\rangle\right)ds.
\end{equation*}
Since $\abs{\nabla\varphi}\leq\operatorname{Lip}\left(\varphi\right)$,
$\abs{\nabla\psi}\leq\operatorname{Lip}\left(\psi\right)$ and
$\norm{\mathbf Q_s}_{\mathrm{op}}\leq\norm{\mathbf Q_s}_{\mathrm{HS}}$,
the Cauchy--Schwarz inequality and Lemma~\ref{lem:cross-malliavin} yield
\begin{align*}
\abs{\Cov\left(\varphi\left(\mathbb F\right),\psi\left(\mathbb G\right)\right)}
&\leq\operatorname{Lip}\left(\varphi\right)\operatorname{Lip}\left(\psi\right)
\sup_{0\leq s\leq1}\left(\E\left(\norm{\mathbf Q_s}_{\mathrm{HS}}^2\right)\right)^{1/2}\\
&\leq\operatorname{Lip}\left(\varphi\right)\operatorname{Lip}\left(\psi\right)
\left(\sum_{i=1}^d\sum_{j=1}^e\mathcal A_{p_i,q_j}\left(f_i,g_j\right)^2\right)^{1/2}\\
&=\operatorname{Lip}\left(\varphi\right)\operatorname{Lip}\left(\psi\right)
\norm{\mathbf A\left(\mathbf f,\mathbf g\right)}_{\mathrm{HS}}.
\end{align*}

Let now $\varphi$ and $\psi$ be Lipschitz. For $\Lambda>0$, let
$\varphi_\Lambda=\max\left\{-\Lambda,\min\left\{\Lambda,\varphi\right\}\right\}$,
which is bounded and satisfies
$\operatorname{Lip}\left(\varphi_\Lambda\right)\leq\operatorname{Lip}\left(\varphi\right)$,
and let $\varphi_{\Lambda,\varepsilon}=\varphi_\Lambda*\theta_\varepsilon$,
where $\theta_\varepsilon\left(z\right)=\varepsilon^{-d}\theta\left(z/\varepsilon\right)$
for a nonnegative $\theta\in C_c^\infty\left(\R^d\right)$ with
$\int\theta=1$ and $\theta\left(z\right)=0$ for $\abs{z}\geq1$. Then
$\nabla\varphi_{\Lambda,\varepsilon}=\left(\nabla\varphi_\Lambda\right)*\theta_\varepsilon$
and
$\partial_{kl}^2\varphi_{\Lambda,\varepsilon}=\left(\partial_k\varphi_\Lambda\right)*\partial_l\theta_\varepsilon$
are bounded, so that $\varphi_{\Lambda,\varepsilon}\in C_b^2\left(\R^d\right)$,
$\operatorname{Lip}\left(\varphi_{\Lambda,\varepsilon}\right)\leq\operatorname{Lip}\left(\varphi\right)$
and
$\norm{\varphi_{\Lambda,\varepsilon}-\varphi_\Lambda}_\infty\leq\varepsilon\operatorname{Lip}\left(\varphi\right)$.
Define $\psi_{\Lambda,\varepsilon}$ similarly. By the first step,
\eqref{eq:covariance-inequality} holds for the pair
$\left(\varphi_{\Lambda,\varepsilon},\psi_{\Lambda,\varepsilon}\right)$
with the constants $\operatorname{Lip}\left(\varphi\right)$ and
$\operatorname{Lip}\left(\psi\right)$. Letting first
$\varepsilon\to0$, by uniform convergence of bounded functions, and then
$\Lambda\to\infty$, by dominated convergence (note that
$\abs{\varphi_\Lambda\left(x\right)}\leq\abs{\varphi\left(0\right)}+\operatorname{Lip}\left(\varphi\right)\abs{x}$
and that $\mathbb F$ and $\mathbb G$ are square-integrable), we obtain
the first inequality in \eqref{eq:covariance-inequality}.

Finally, \eqref{eq:A-two-sided-equivalence} and \eqref{eq:D-vs-Delta}
give, for every $i,j$,
\begin{equation*}
\mathcal A_{p_i,q_j}\left(f_i,g_j\right)^2
\leq
\frac{\left(c_{p_i,q_j}^+\right)^2}{p_i! q_j!}
\Delta_{p_i,q_j}\left(f_i,g_j\right),
\end{equation*}
and summing over $i,j$ yields
\begin{equation}
\label{eq:AHS-vs-Delta}
\norm{\mathbf A\left(\mathbf f,\mathbf g\right)}_{\mathrm{HS}}
\leq \left(\max_{i,j}\frac{c_{p_i,q_j}^+}{\sqrt{p_i! q_j!}}\right)
\sqrt{\boldsymbol\Delta\left(\mathbf f,\mathbf g\right)},
\end{equation}
which is the second inequality in \eqref{eq:covariance-inequality}.
\end{proof}

\subsection{Control of $Z_2$ and proof of Theorem~\ref{thm:W2}}\label{sec:W2}

Throughout this subsection we set
$\mu=\mathcal L\left(\mathbb F,\mathbb G\right)$ and
$\nu=\mathcal L\left(\mathbb F\right)\otimes\mathcal L\left(\mathbb G\right)$.
Both measures belong to $\mathcal P_2\left(\R^{d+e}\right)$ and are
centered. In particular, $Z_2\left(\mu,\nu\right)$ is finite and
Theorem~\ref{thm:BB} applies, so that the main task is to bound
$Z_2\left(\mu,\nu\right)$ by the contraction quantities.

\begin{proposition}
\label{prop:Z2}
With the above notation,
\begin{equation}
\label{eq:Z2-A}
Z_2\left(\mu,\nu\right)
\leq
\min\left\{
\norm{\mathbf A\left(\mathbf f,\mathbf g\right)}_{\ell^1},
\sqrt{d\wedge e}\norm{\mathbf A\left(\mathbf f,\mathbf g\right)}_{\mathrm{HS}}
\right\}.
\end{equation}
\end{proposition}

\begin{proof}
Let $u\in C^{1,1}\left(\R^{d+e}\right)$ satisfy
$\operatorname{Lip}\left(\nabla u\right)\leq1$. Since $\mu$ and $\nu$ have the
same mean, adding or subtracting an affine function does not
change
\begin{equation*}
 \int u d\mu-\int u d\nu.
\end{equation*}
We may therefore replace $u$ by
\begin{equation}
\label{eq:affine-normalization-Z2}
 \widetilde u\left(z\right)
 =u\left(z\right)-u\left(0\right)-\left\langle\nabla u\left(0\right),z\right\rangle.
\end{equation}
Then
\begin{equation*}
 \widetilde u\left(0\right)=0,
 \qquad
 \nabla\widetilde u\left(0\right)=0,
 \qquad
 \operatorname{Lip}\left(\nabla\widetilde u\right)\leq1.
\end{equation*}
In particular,
\begin{equation}
\label{eq:u-quadratic-bound}
 \abs{\nabla\widetilde u\left(z\right)}\leq \abs{z},
 \qquad
 \abs{\widetilde u\left(z\right)}\leq\frac12\abs{z}^2.
\end{equation}
Indeed, the first inequality follows immediately from the Lipschitz
property of the gradient, and the second follows from
\begin{equation*}
 \widetilde u\left(z\right)
 =\int_0^1\left\langle\nabla\widetilde u\left(tz\right),z\right\rangle dt.
\end{equation*}

Let $\theta\in C_c^\infty\left(\R^{d+e}\right)$ be nonnegative, with
$\int\theta=1$ and $\theta\left(z\right)=0$ for $\abs{z}\geq1$, and set
$\theta_\varepsilon\left(z\right)=\varepsilon^{-\left(d+e\right)}\theta\left(z/\varepsilon\right)$ and
\begin{equation*}
 u_\varepsilon=\widetilde u*\theta_\varepsilon.
\end{equation*}
Then $u_\varepsilon\in C^\infty\left(\R^{d+e}\right)$. Since
$\nabla\widetilde u$ is continuous and globally Lipschitz,
\begin{equation*}
 \nabla u_\varepsilon
 =\left(\nabla\widetilde u\right)*\theta_\varepsilon.
\end{equation*}
Consequently, for all $x,y$,
\begin{equation*}
 \abs{\nabla u_\varepsilon\left(x\right)-\nabla u_\varepsilon\left(y\right)}
 \leq
 \int \abs{\nabla\widetilde u\left(x-z\right)-
          \nabla\widetilde u\left(y-z\right)}\theta_\varepsilon\left(z\right) dz
 \leq \abs{x-y}.
\end{equation*}
Thus
\begin{equation*}
 \sup_z\norm{\nabla^2u_\varepsilon\left(z\right)}_{\mathrm{op}}\leq1.
\end{equation*}
Lemma~\ref{lem:interpolation-bounded-hessian}, applied first in
its coordinate form \eqref{eq:bounded-hessian-test-bound} and then in
its matrix form \eqref{eq:bounded-hessian-matrix-bound}, yields
\begin{equation}
\label{eq:ueps-Z2-bound}
 \abs{\int u_\varepsilon d\mu-
       \int u_\varepsilon d\nu}
 \leq
 \min\left\{
 \norm{\mathbf A\left(\mathbf f,\mathbf g\right)}_{\ell^1},
 \sqrt{d\wedge e} \norm{\mathbf A\left(\mathbf f,\mathbf g\right)}_{\mathrm{HS}}
 \right\}.
\end{equation}

It remains to pass to the limit $\varepsilon\downarrow0$. Since
$\widetilde u$ is continuous, $u_\varepsilon\left(z\right)\to\widetilde u\left(z\right)$ for
every $z$. For $0<\varepsilon\leq1$, using
\eqref{eq:u-quadratic-bound},
\begin{align*}
 \abs{u_\varepsilon\left(z\right)}
 \leq \frac12\int \abs{z-y}^2\theta_\varepsilon\left(y\right) dy\leq \abs{z}^2+
       \int \abs{y}^2\theta_\varepsilon\left(y\right) dy\leq \abs{z}^2+1.
\end{align*}
The right-hand side is integrable under both $\mu$ and $\nu$, which
belong to $\mathcal P_2\left(\R^{d+e}\right)$. Dominated convergence gives
\begin{equation*}
 \int u_\varepsilon d\mu-\int u_\varepsilon d\nu
 \longrightarrow
 \int\widetilde u d\mu-\int\widetilde u d\nu.
\end{equation*}
Combining this with \eqref{eq:ueps-Z2-bound} and recalling the affine
normalization \eqref{eq:affine-normalization-Z2}, we obtain
\begin{equation*}
 \abs{\int u d\mu-\int u d\nu}
 \leq
 \min\left\{
 \norm{\mathbf A\left(\mathbf f,\mathbf g\right)}_{\ell^1},
 \sqrt{d\wedge e} \norm{\mathbf A\left(\mathbf f,\mathbf g\right)}_{\mathrm{HS}}
 \right\}.
\end{equation*}
Taking the supremum over the class in \eqref{eq:Z2-def} proves
\eqref{eq:Z2-A}.
\end{proof}

\begin{proof}[Proof of Theorem~\ref{thm:W2}]
By Theorem~\ref{thm:BB} and Proposition~\ref{prop:Z2},
$W_2\left(\mu,\nu\right)^2\leq4Z_2\left(\mu,\nu\right)$, which gives
\eqref{eq:W2-A}. The upper bound in \eqref{eq:A-two-sided-equivalence}
implies
\begin{equation*}
\norm{\mathbf A\left(\mathbf f,\mathbf g\right)}_{\ell^1}
\leq
c_{\mathbf p,\mathbf q}^+
\mathfrak D\left(\mathbf f,\mathbf g\right),
\end{equation*}
which, together with the first term of the minimum in \eqref{eq:W2-A},
proves \eqref{eq:W2-D-direct}. Substituting \eqref{eq:AHS-vs-Delta}
into the second term of the minimum in \eqref{eq:W2-A} and recalling
\eqref{eq:K-orders-W2} proves \eqref{eq:W2-Delta-direct}. Finally,
\eqref{eq:W1-W2-monotonicity} shows that the same upper bounds hold for
$W_1$.
\end{proof}

\section{Optimality}\label{sec:optimality}

In this section we prove Theorem~\ref{thm:optimality}. Both parts rely
on explicit examples in the first Wiener chaos, for which all the
quantities involved can be computed.

\subsection{Optimality of the square-root scale}\label{sec:optimality-d2}

The next elementary example shows that the exponent $1/2$ in
\eqref{eq:main-Delta} cannot be replaced by any exponent $\gamma>1/2$.

\begin{proposition}
\label{prop:optimality-d2}
For every $\rho\in\left[-1,1\right]$, there exist standard Gaussian
random variables $F=I_1\left(f\right)$ and $G=I_1\left(g\right)$ with
$\left\langle f,g\right\rangle_H=\rho$, such that
$\mathcal A_{1,1}\left(f,g\right)=\abs{\rho}$,
$\Delta_{1,1}\left(f,g\right)=2\rho^2$ and
\begin{equation}
\label{eq:optimality-lower}
d_2 \left(\mathcal L\left(F,G\right),
\mathcal L\left(F\right)\otimes\mathcal L\left(G\right)\right)
\geq e^{-1}\abs{\sinh\rho}
\geq e^{-1}\abs{\rho}.
\end{equation}
\end{proposition}

\begin{proof}
Take $H=\R^2$, $f=e_1$ and
$g=\rho e_1+\sqrt{1-\rho^2} e_2$. Then $\left(F,G\right)$ is a centered
standard Gaussian pair with correlation $\rho$. For $p=q=1$,
\eqref{eq:A-kappa} reduces to
$\mathcal A_{1,1}\left(f,g\right)=\abs{\left\langle f,g\right\rangle_H}=\abs{\rho}$,
and \eqref{eq:NR-formula} gives $\Delta_{1,1}\left(f,g\right)=2\rho^2$.
Consider $h_0\left(x,y\right)=\sin x\sin y$. Every derivative of $h_0$
of order at most two has sup norm at most one, so with the norm
\eqref{eq:d2norm-new} we have $\norm{h_0}_2\leq1$. If $\left(X,Y\right)$
are independent standard Gaussian variables, then
$\E\left(h_0\left(X,Y\right)\right)=0$. On the other hand,
\begin{align*}
\E\left(h_0\left(F,G\right)\right)
&=\frac12\left(\E\left(\cos\left(F-G\right)\right)-\E\left(\cos\left(F+G\right)\right)\right)\\
&=\frac12\left(e^{-\left(1-\rho\right)}-e^{-\left(1+\rho\right)}\right)
=e^{-1}\sinh\left(\rho\right).
\end{align*}
Therefore $h_0$ is an admissible test function in
\eqref{eq:d2def-new}, and
\begin{equation*}
d_2 \left(\mathcal L\left(F,G\right),
\mathcal L\left(F\right)\otimes\mathcal L\left(G\right)\right)
\geq\abs{\E\left(h_0\left(F,G\right)\right)-\E\left(h_0\left(X,Y\right)\right)}
=e^{-1}\abs{\sinh\rho}
\geq e^{-1}\abs{\rho}.
\end{equation*}
This proves \eqref{eq:optimality-lower}.
\end{proof}

\subsection{Optimality of the $W_1$ and $W_2$ rates in the multivariate class}\label{sec:optimality-W}

The exponents in Theorem~\ref{thm:W2} cannot be improved in the
vector-valued setting, even if every component belongs to the first
Wiener chaos. The same example gives lower bounds for both $W_1$ and
$W_2$.

\begin{proposition}
\label{prop:optimality-W}
For every $\rho\in\left(0,1\right]$, there exist first-chaos vectors
$\mathbb F_\rho=\left(I_1\left(f_1\right),I_1\left(f_2\right)\right)$ and
$\mathbb G_\rho=\left(I_1\left(g_1\right),I_1\left(g_2\right)\right)$
\textup{(}thus $d=e=2$\textup{)}, with standard Gaussian components, whose
only nonzero cross inner product is
$\left\langle f_2,g_2\right\rangle_H=\rho^2$, such that, with
$\mathbf f_\rho=\left(f_1,f_2\right)$, $\mathbf g_\rho=\left(g_1,g_2\right)$,
$\mu_\rho=\mathcal L\left(\mathbb F_\rho,\mathbb G_\rho\right)$ and
$\nu_\rho=\mathcal L\left(\mathbb F_\rho\right)\otimes\mathcal L\left(\mathbb G_\rho\right)$,
\begin{equation*}
\norm{\mathbf A\left(\mathbf f_\rho,\mathbf g_\rho\right)}_{\ell^1}
=\norm{\mathbf A\left(\mathbf f_\rho,\mathbf g_\rho\right)}_{\mathrm{HS}}
=\rho^2,
\qquad
\boldsymbol\Delta\left(\mathbf f_\rho,\mathbf g_\rho\right)=2\rho^4,
\end{equation*}
and
\begin{equation*}
W_1\left(\mu_\rho,\nu_\rho\right)\geq\frac{\rho}{\sqrt\pi},
\qquad
W_2\left(\mu_\rho,\nu_\rho\right)\geq\sqrt{2-\sqrt2}\rho.
\end{equation*}
\end{proposition}

\begin{proof}
Let $H=\R^3$ with orthonormal basis $\left(e_1,e_2,e_3\right)$, and let
\begin{equation*}
 X=W\left(e_1\right),\qquad Y=W\left(e_2\right),\qquad U=W\left(e_3\right),
\end{equation*}
so that $X,Y,U$ are independent standard Gaussian random variables.
For $\rho\in\left(0,1\right]$ set $a_\rho=\sqrt{1-\rho^2}$, so that
$a_\rho^2+\rho^2=1$, and define
\begin{equation*}
 \mathbb F_\rho
 =\left(X,a_\rho X+\rho U\right),
 \qquad
 \mathbb G_\rho
 =\left(Y,a_\rho Y+\rho U\right).
\end{equation*}
Every component is a standard Gaussian variable. The corresponding
first-chaos kernels are
\begin{equation*}
 f_1=e_1,\qquad
 f_2=a_\rho e_1+\rho e_3,
 \qquad
 g_1=e_2,\qquad
 g_2=a_\rho e_2+\rho e_3.
\end{equation*}
Their cross inner products vanish except for $\left\langle
  f_2,g_2\right\rangle_H=\rho^2$. For $p=q=1$, definition \eqref{eq:Adef} reduces to
$\mathcal A_{1,1}\left(f,g\right)=\abs{\left\langle f,g\right\rangle_H}$. Consequently, the matrix $\mathbf A\left(\mathbf f_\rho,\mathbf g_\rho\right)$
has a single nonzero entry, equal to $\rho^2$, and
\begin{equation}
\label{eq:A-optimal-example}
 \norm{\mathbf A\left(\mathbf f_\rho,\mathbf g_\rho\right)}_{\ell^1}
 =\norm{\mathbf A\left(\mathbf f_\rho,\mathbf g_\rho\right)}_{\mathrm{HS}}
 =\rho^2.
\end{equation}
Moreover, by the first-chaos identity
$\Delta_{1,1}\left(f,g\right)=2\left\langle f,g\right\rangle_H^2$,
\begin{equation}
\label{eq:Delta-optimal-example}
 \boldsymbol\Delta\left(\mathbf f_\rho,
                    \mathbf g_\rho\right)
 =2\rho^4.
\end{equation}

To extract the lower
bound we project onto the ``difference'' coordinates: define the linear
map $T_\rho \colon \R^4\to\R^2$ by
\begin{equation*}
 T_\rho\left(x_1,x_2,y_1,y_2\right)
 =\left(x_2-a_\rho x_1,
    y_2-a_\rho y_1\right).
\end{equation*}
For every $z\in\R^4$, Cauchy--Schwarz gives $\abs{T_\rho z}^2
\leq\left(1+a_\rho^2\right)\abs{z}^2$, so
\begin{equation}
\label{eq:T-Lip}
 \operatorname{Lip}\left(T_\rho\right)
 \leq\sqrt{1+a_\rho^2}\leq\sqrt2.
\end{equation}
Under $\mu_\rho$, $T_\rho\left(\mathbb F_\rho,
                \mathbb G_\rho\right)
 =\rho\left(U,U\right)$. Under the product law $\nu_\rho$, the two blocks may be realized
independently, so $T_{\rho\#}\nu_\rho
 =\mathcal L\left(\rho\left(U_1,U_2\right)\right)$, where $U_1,U_2$ are independent standard Gaussians. Therefore
\begin{equation}
\label{eq:projected-laws-optimal}
 T_{\rho\#}\mu_\rho
 =\mathcal L\left(\rho\left(U,U\right)\right),
 \qquad
 T_{\rho\#}\nu_\rho
 =\mathcal L\left(\rho\left(U_1,U_2\right)\right).
\end{equation}

We first obtain a $W_1$ lower bound. Define
\begin{equation*}
 \phi\left(x,y\right)=\frac{\abs{x-y}}{\sqrt2},\qquad \left(x,y\right)\in\R^2.
\end{equation*}
The map $\left(x,y\right)\mapsto x-y$ has Euclidean operator norm $\sqrt2$, so
$\phi$ is $1$-Lipschitz. Therefore \eqref{eq:KR-duality} and
\eqref{eq:projected-laws-optimal} give
\begin{align*}
 W_1 \left(T_{\rho\#}\mu_\rho,
             T_{\rho\#}\nu_\rho\right)
 \geq
 \abs{
 \E\left(\phi\left(\rho U,\rho U\right)\right)
 -\E\left(\phi\left(\rho U_1,\rho U_2\right)\right)
 }=\frac{\rho}{\sqrt2} \E\left(\abs{U_1-U_2}\right).
\end{align*}
Since $U_1-U_2\sim N\left(0,2\right)$,
$\E\left(\abs{U_1-U_2}\right)=2/\sqrt\pi$, and consequently
\begin{equation}
\label{eq:projected-W1-lower}
 W_1 \left(T_{\rho\#}\mu_\rho,
             T_{\rho\#}\nu_\rho\right)
 \geq \rho\sqrt{\frac{2}{\pi}}.
\end{equation}
By the Lipschitz push-forward estimate
\eqref{eq:Wp-Lipschitz-pushforward} and \eqref{eq:T-Lip},
\begin{equation*}
 W_1 \left(T_{\rho\#}\mu_\rho,
             T_{\rho\#}\nu_\rho\right)
 \leq \operatorname{Lip}\left(T_\rho\right)
 W_1\left(\mu_\rho,\nu_\rho\right)
 \leq \sqrt2 W_1\left(\mu_\rho,\nu_\rho\right).
\end{equation*}
Combining this with \eqref{eq:projected-W1-lower} yields
\begin{equation}
\label{eq:W1-lower-optimal-example}
 W_1\left(\mu_\rho,\nu_\rho\right)
 \geq \frac{\rho}{\sqrt\pi}.
\end{equation}

We next compute the $W_2$ distance between the two laws in
\eqref{eq:projected-laws-optimal}. By homogeneity it is enough to take
$\rho=1$. For any coupling of a standard Gaussian $V$ and a
standard Gaussian vector $\left(V_1,V_2\right)$ with independent coordinates,
\begin{align*}
 \E\left(\abs{\left(V,V\right)-\left(V_1,V_2\right)}^2\right)
 &=4-2\E\left(V\left(V_1+V_2\right)\right)
 \geq4-2\sqrt{\E\left(V^2\right)\E\left(\left(V_1+V_2\right)^2\right)}
 =4-2\sqrt2.
\end{align*}
The lower bound is attained by taking $V_1,V_2$ independent standard
Gaussians and setting $V=\left(V_1+V_2\right)/\sqrt2$. Hence
\begin{equation}
\label{eq:projected-W2-exact}
 W_2 \left(
 \mathcal L\left(\rho\left(U,U\right)\right),
 \mathcal L\left(\rho\left(U_1,U_2\right)\right)
 \right)^2
 =\rho^2\left(4-2\sqrt2\right).
\end{equation}
By \eqref{eq:Wp-Lipschitz-pushforward},
\begin{equation*}
 W_2\left(T_{\rho\#}\mu_\rho,
     T_{\rho\#}\nu_\rho\right)
 \leq
 \operatorname{Lip}\left(T_\rho\right)
 W_2\left(\mu_\rho,\nu_\rho\right).
\end{equation*}
Combining this with \eqref{eq:T-Lip} and
\eqref{eq:projected-W2-exact} gives
\begin{equation}
\label{eq:W2-lower-optimal-example}
 W_2\left(\mu_\rho,\nu_\rho\right)
 \geq
 \sqrt{2-\sqrt2} \rho.
\end{equation}
Together with \eqref{eq:A-optimal-example}, \eqref{eq:Delta-optimal-example}
and \eqref{eq:W1-lower-optimal-example}, this proves the proposition.
\end{proof}

\subsection{Proof of Theorem~\ref{thm:optimality}}

\begin{proof}[Proof of Theorem~\ref{thm:optimality}]
\textup{(i)} Let $\gamma>1$, and suppose that a finite constant
$C_\gamma$ as in part~\textup{(i)} exists for $\mathcal A_{1,1}$. For the
pairs of Proposition~\ref{prop:optimality-d2},
\eqref{eq:optimality-lower} gives
$e^{-1}\abs{\rho}\leq C_\gamma\abs{\rho}^\gamma$ for every
$0<\abs{\rho}\leq1$, that is,
$e^{-1}\leq C_\gamma\abs{\rho}^{\gamma-1}$, which is impossible as
$\rho\to0$. Similarly, if $\gamma>1/2$ and a uniform bound in terms of
$\Delta_{1,1}^\gamma$ held, then, since
$\Delta_{1,1}\left(f,g\right)=2\rho^2$, we would get
$e^{-1}\abs{\rho}\leq2^\gamma C_\gamma\abs{\rho}^{2\gamma}$ for every
$0<\abs{\rho}\leq1$, which is impossible as $\rho\to0$ because
$2\gamma-1>0$.

\textup{(ii)} Let $r\in\left\{1,2\right\}$. By
Proposition~\ref{prop:optimality-W} and
\eqref{eq:W1-W2-monotonicity},
$W_r\left(\mu_\rho,\nu_\rho\right)\geq W_1\left(\mu_\rho,\nu_\rho\right)\geq\rho/\sqrt\pi$
for every $\rho\in\left(0,1\right]$. If one of the first two bounds in
part~\textup{(ii)} held with $\gamma>1/2$, we would get
$\rho/\sqrt\pi\leq C\rho^{2\gamma}$, which is impossible as
$\rho\downarrow0$ because $2\gamma-1>0$. If the third bound held with
$\eta>1/4$, we would get $\rho/\sqrt\pi\leq2^\eta C\rho^{4\eta}$, which
is impossible as $\rho\downarrow0$ because $4\eta-1>0$.
\end{proof}

\section{Concluding remarks and open questions}\label{sec:concluding}

\medskip\noindent\emph{Wasserstein rates for a single pair.}
The example behind Theorem~\ref{thm:optimality}\textup{(ii)} is
genuinely multivariate. For a single pair in the first Wiener chaos, the
square-root rate holds for $W_2$. Indeed, let $F=I_1\left(f\right)$ and
$G=I_1\left(g\right)$ be standard Gaussian random variables with
$\left\langle f,g\right\rangle_H=\rho$, and set $a_\rho=\sqrt{1-\rho^2}$.
If $X$ and $Y$ are independent standard Gaussian random variables, then
$\left(X,\rho X+a_\rho Y\right)$ has law $\mathcal L\left(F,G\right)$ and
$\left(X,Y\right)$ has law
$\mathcal L\left(F\right)\otimes\mathcal L\left(G\right)$. This coupling
gives
\begin{equation*}
W_2\left(\mathcal L\left(F,G\right),
\mathcal L\left(F\right)\otimes\mathcal L\left(G\right)\right)^2
\leq\E\left(\left(\rho X+\left(a_\rho-1\right)Y\right)^2\right)
=\rho^2+\left(1-a_\rho\right)^2
\leq2\rho^2=\Delta_{1,1}\left(f,g\right),
\end{equation*}
since $0\leq1-a_\rho=\rho^2/\left(1+a_\rho\right)\leq\abs{\rho}$. We do
not know whether a bound of the form
$W_2\left(\mathcal L\left(F,G\right),\mathcal L\left(F\right)\otimes\mathcal L\left(G\right)\right)\leq C_{p,q}\sqrt{\Delta_{p,q}\left(f,g\right)}$
holds for a single pair $F=I_p\left(f\right)$, $G=I_q\left(g\right)$ of
arbitrary orders.

\medskip\noindent\emph{Reverse inequalities.}
Theorems~\ref{thm:main-new} and~\ref{thm:W2} bound the distance to
independence by the independence defect. Conversely, the defect is
controlled by the quadratic Wasserstein distance.

\begin{remark}
\label{rmk:reverse}
Let $\mathbb F$ and $\mathbb G$ be as in \eqref{eq:FG-vectors}, let
$\mu=\mathcal L\left(\mathbb F,\mathbb G\right)$,
$\nu=\mathcal L\left(\mathbb F\right)\otimes\mathcal L\left(\mathbb G\right)$
and
$\sigma^2=\E\left(\abs{\mathbb F}^2\right)+\E\left(\abs{\mathbb G}^2\right)$.
There exists a constant $C>0$, depending only on $d$, $e$ and the chaos
orders, such that
\begin{equation*}
\boldsymbol\Delta\left(\mathbf f,\mathbf g\right)
\leq C\sigma^3W_2\left(\mu,\nu\right).
\end{equation*}
Indeed, let $\left(Z,Z'\right)$ be a coupling of $\mu$ and $\nu$ such that
$\E\left(\abs{Z-Z'}^2\right)=W_2\left(\mu,\nu\right)^2$, and let
$h_{ij}\left(x,y\right)=x_i^2y_j^2$. Since the two blocks of a random
vector with law $\nu$ are independent and have the laws of $\mathbb F$
and $\mathbb G$, one has
$\Delta_{p_i,q_j}\left(f_i,g_j\right)=\E\left(h_{ij}\left(Z\right)\right)-\E\left(h_{ij}\left(Z'\right)\right)$.
Moreover, $\abs{\nabla h_{ij}\left(z\right)}\leq\abs{z}^3$, so that
$\abs{h_{ij}\left(Z\right)-h_{ij}\left(Z'\right)}\leq\abs{Z-Z'}\left(\abs{Z}+\abs{Z'}\right)^3$,
and the Cauchy--Schwarz inequality yields
\begin{equation*}
\Delta_{p_i,q_j}\left(f_i,g_j\right)
\leq W_2\left(\mu,\nu\right)
\left(\E\left(\left(\abs{Z}+\abs{Z'}\right)^6\right)\right)^{1/2}.
\end{equation*}
By hypercontractivity of Wiener chaos (see, e.g.,~\cite{N}), the sixth
moments of $\abs{Z}$ and $\abs{Z'}$ are bounded by a constant multiple of
$\sigma^6$, and summing over $i,j$ gives the claim.
\end{remark}

Together with Theorem~\ref{thm:W2}, Remark~\ref{rmk:reverse} shows that,
for vectors with bounded variance, $W_2\left(\mu,\nu\right)$ and
$\boldsymbol\Delta\left(\mathbf f,\mathbf g\right)$ vanish simultaneously
and are comparable up to powers. We do not know the optimal form of such
reverse inequalities, in particular for the smooth Wasserstein distance
$d_2$.

\medskip\noindent\emph{Dependence on the chaos orders.}
The constants in Theorems~\ref{thm:main-new} and~\ref{thm:W2} grow with
the chaos orders. For instance,
$\kappa_{p,q,1}=pq\sqrt{\left(p+q-2\right)!}$. We have not tried to
optimize this dependence, which would be relevant for functionals with
infinitely many chaos components.

\end{document}